\documentclass[10.5pt,a4paper,reqno]{amsart}
\numberwithin{equation}{section}

\usepackage[margin=25mm]{geometry}
\usepackage[T1]{fontenc}
\usepackage[utf8]{inputenc}
\usepackage{lmodern}
\usepackage{microtype}

\usepackage{amsmath,amssymb,amsthm}
\usepackage{mathrsfs}
\usepackage{latexsym}

\usepackage{marginnote}
\usepackage{verbatim}
\usepackage{xcolor}

\usepackage[
colorlinks=true,
linkcolor=blue,
citecolor=blue,
urlcolor=blue
]{hyperref}

\makeatletter
\def\l@section{\@tocline{1}{3pt}{0pt}{2.4em}{}}
\def\l@subsection{\@tocline{2}{1pt}{3.8em}{3.2em}{}}
\makeatother

\newcommand{\bbC}{\mathbb C}

\newcommand{\bbN}{\mathbb N}
\newcommand{\bbP}{\mathbb P}
\newcommand{\bbQ}{\mathbb Q}
\newcommand{\bbR}{\mathbb R}

\newcommand{\bbZ}{\mathbb Z}

\newcommand{\cB}{\mathcal B}

\newcommand{\cD}{\mathcal D}
\newcommand{\cE}{\mathcal E}
\newcommand{\cF}{\mathcal F}

\newcommand{\cH}{\mathcal H}

\newcommand{\cL}{\mathcal L}
\newcommand{\cM}{\mathcal M}
\newcommand{\cN}{\mathcal N}
\newcommand{\cO}{\mathcal O}

\newcommand{\cR}{\mathcal R}
\newcommand{\cS}{\mathcal S}

\newcommand{\cU}{\mathcal U}

\newcommand{\sF}{\mathscr F}

\newcommand{\sM}{\mathscr M}

\newcommand{\sS}{\mathscr S}

\renewcommand{\Re}{\operatorname{Re}}
\renewcommand{\Im}{\operatorname{Im}}

\DeclareMathOperator{\tr}{tr}

\newcommand{\PW}[2]{\operatorname{PW}_{#1}^{#2}}

\newcommand{\scal}[2]{\langle #1,#2\rangle}
\DeclareMathOperator{\supp}{supp}
\newcommand{\wkstar}{\xrightarrow{w^{*}}}

\theoremstyle{plain}
\newtheorem{thm}{Theorem}[section]
\newtheorem{prop}[thm]{Proposition}
\newtheorem{cor}[thm]{Corollary}
\newtheorem{lem}[thm]{Lemma}

\theoremstyle{definition}

\theoremstyle{remark}

\title[Critical Interpolation and Sampling] {Critical Interpolation and Sampling in Paley--Wiener Spaces in Several Variables}
\author[F. Persico]{Filippo Persico}
\address{Filippo Persico \newline Dipartimento di Matematica, Università
	degli Studi di Milano, Milano, Italy \newline Departament de Matemàtiques i Informàtica, Universitat de Barcelona,
	Barcelona, Spain}
\email{{filippo.persico@unimi.it}}
\thanks{The author is a member of the
	Gruppo Nazionale per l'Analisi Matematica, la Probabilit\`a e le loro Applicazioni (GNAMPA) of the Istituto Nazionale di Alta Matematica (INdAM)}

\begin{document}
	
	\begin{abstract}
		In this paper, we investigate interpolation and sampling at critical density in a broad class of Paley--Wiener spaces in several variables with compact convex spectrum, for \(1<p<\infty\). The classical Euclidean Paley--Wiener spaces constitute a special case of this setting. We prove that every uniformly separated interpolating or sampling sequence at critical density admits a completely interpolating weak limit of its translates. More precisely, in each case we construct an invariant ergodic probability measure on the translation hull, independent of \(p\), whose support consists entirely of completely interpolating sequences. Finally, we establish a necessary condition for the existence of completely interpolating sequences in terms of Fourier multipliers and derive strict density conditions for interpolation and sampling.
	\end{abstract}
	
	\maketitle
	
	\section{Introduction}\label{sec:introduction}
	
	In this paper, we study critical density phenomena for interpolation and sampling in a broad class of Paley--Wiener spaces in several complex variables. We begin by recalling some classical definitions and results.
	
	\medskip
	
	Given a symmetric convex body \(K\subseteq\bbR^m\), \(m\geq1\), we can introduce a natural notion of exponential type for entire functions on \(\bbC^m\). Define a norm on \(\bbC^m\) by setting
	\[
		|z|_K
		:=
		\sup_{\lambda\in K}|\langle\lambda,z\rangle|,
		\qquad z\in\bbC^m,
	\]
	and denote by \(\cE_K(\bbC^m)\) the space of entire functions of exponential type \(K\), that is,
	\[
		\cE_K(\bbC^m)
		:=
		\left\{
		f\in\operatorname{Hol}(\bbC^m):
		\limsup_{|z|\to\infty}
		\frac{\log|f(z)|}{|z|_K}
		\leq1
		\right\}.
	\]
	See \cite{PlancherelPolya,SteinWeiss1971} and also \cite{CalziPeloso2022}. In  particular, when \(m=1\) and \(K=[-\kappa,\kappa]\), with \(\kappa>0\), this is precisely the space of entire functions of exponential type at most \(\kappa\).
	
	For \(0<p\leq\infty\), the classical Paley--Wiener space consists of those functions in \(\cE_K(\bbC^m)\) whose restrictions to \(\bbR^m\) belong to \(L^p(\bbR^m)\). In other words, setting \(f_0:=f|_{\bbR^m}\), we define
	\[
		\PW{K}{p}(\bbC^m)
		:=
		\left\{
		f\in\cE_K(\bbC^m):
		f_0\in L^p(\bbR^m)
		\right\},
	\]
	endowed with the complete quasi-norm \(\|f\|_{\PW{K}{p}(\bbC^m)}:=\|f_0\|_{L^p(\bbR^m)}\).
	
	A fundamental feature of these spaces is the correspondence between the exponential growth of their functions and the spectrum of their restrictions to \(\bbR^m\). In one complex variable, this correspondence is established by the classical Paley--Wiener theorem \cite{PaleyWiener1934} for \(p=2\), and extends to the range \(1\leq p\leq\infty\); see \cite[Theorem~4]{Andersen2014}. The analogous characterization in several complex variables is established by \cite[Theorem~1.10]{CalziPeloso2022}. Specifically, for every \(0<p\leq\infty\), the restriction map \(f\mapsto f_0\) induces an isometric isomorphism between \(\PW{K}{p}(\bbC^m)\) and the closed subspace
	\[
		\PW{K}{p}(\bbR^m)
		:=
		\left\{
		g\in\cS'(\bbR^m)\cap L^p(\bbR^m):
		\supp\widehat{g}\subseteq K
		\right\}
	\]
	of \(L^p(\bbR^m)\), where the Fourier transform is understood in the distributional sense. Throughout the paper, we use the same Fourier transform convention as in
	\cite{CalziPeloso2022,CalziPelosoCarlesonSampling}, namely
	\[
		\widehat g(\lambda)
		:=
		\int_{\bbR^m}g(x)e^{-i\langle\lambda,x\rangle}\,dx,
		\qquad g\in L^1(\bbR^m).
	\]
	
	\medskip
	
	The holomorphic realization of the classical Paley--Wiener spaces suggests a natural direction in which to extend the setting described above. Rather than considering entire functions on \(\bbC^m\) whose restrictions to the real subspace \(\bbR^m\) satisfy suitable integrability conditions, one may consider entire functions on \(\bbC^{n+m}\) and impose analogous integrability conditions on their restrictions to other submanifolds of the ambient complex space. A particularly interesting class of such submanifolds is provided by
	Siegel CR submanifolds, which carry a natural nilpotent Lie group structure and admit an associated group Fourier transform; see
	\cite{PR,Calzi,CalziPeloso2021,CalziPeloso2022}. The corresponding spaces of entire functions of exponential type extend those first introduced by Monguzzi, Peloso and Salvatori in the Heisenberg setting
	\cite{MonguzziPelosoSalvatori2022}, and were developed in this more general framework by Calzi and Peloso \cite{CalziPeloso2022,CalziPelosoCarlesonSampling}, under the name of Bernstein spaces on Siegel CR manifolds.
	
	More precisely, given a complex Hilbert space \(E\) of dimension \(n\geq0\), a real Hilbert space \(F\) of dimension \(m\geq1\),\footnote{The reader unfamiliar with Fourier analysis
	on nilpotent Lie groups may, throughout the paper, think of \(E\) and \(F\) as \(\bbC^n\) and \(\bbR^m\), respectively, equipped with their
	standard inner products.} and a Hermitian map \(\Phi\colon E\times E\to F_\bbC\) linear in its first argument, we consider the quadratic CR manifold (cf.~\cite{Boggess,PR})
	\[
		\cM
		:=
		\left\{
		(\zeta,x+i\Phi(\zeta)):
		\zeta\in E,\ x\in F
		\right\}.
	\]
	Here and throughout the paper, we write \(\Phi(\zeta):=\Phi(\zeta,\zeta)\). Then, \(\cM\) is a CR submanifold of \(E\times F_\bbC\simeq\bbC^{n+m}\), of CR dimension \(n\) and real codimension \(m\). In particular, when \(n=0\), the manifold \(\cM\) reduces to the real subspace \(F\) of its complexification \(F_\bbC\).
	
	The manifold \(\cM\) can be canonically identified with a two-step nilpotent Lie group, namely \(\cN:=E\times F\), endowed with the product
	\[
		(\zeta,x)(\zeta',x')
		:=
		(\zeta+\zeta',x+x'+2\Im\Phi(\zeta,\zeta'))
	\]
	for every \((\zeta,x),(\zeta',x')\in E\times F\). Indeed, notice that \(\cN\) acts freely and affinely on the complex space \(E\times F_\bbC\) as
	\[
		(\zeta,x)\cdot(\zeta',z')
		:=
		(\zeta+\zeta',x+i\Phi(\zeta)+z'+2i\Phi(\zeta',\zeta)),
	\]
	and, in particular, \(\cN\) acts simply transitively on \(\cM=\cN\cdot(0,0)\). The canonical identification is therefore given by
	\[
		\cN\ni(\zeta,x)
		\longmapsto
		(\zeta,x+i\Phi(\zeta))\in\cM.
	\]
	
	Let \(\theta:=\frac12\) if \(n>0\), and \(\theta:=1\) if \(n=0\). We fix and denote by \(d\) a left-invariant \(\theta\)-homogeneous distance on \(\cN\), with respect to the dilations given by \(t\cdot(\zeta,x):=(t^{1/2}\zeta,tx)\). We equip \(\cN\) with its Haar measure, normalized so as to coincide with the \((2n+m)\)-dimensional Hausdorff measure \(\cH^{2n+m}\) associated with \(E\times F\). Notice that, under the canonical identification of \(\cN\) with \(\cM\), this measure does not, in general, coincide with the restriction to \(\cM\) of the \((2n+m)\)-dimensional Hausdorff measure on \(E\times F_\bbC\).
	
	From now on, we assume that the Hermitian mapping \(\Phi\) is such that the open convex cone
	\[
		\Lambda_+
		:=
		\left\{
		\lambda\in F':
		\forall\zeta\in E\setminus\{0\}\ 
		\scal{\lambda}{\Phi(\zeta)}>0
		\right\}
	\]
	is non-empty. In this case, \(\cM\) is called a Siegel CR submanifold of \(E\times F_\bbC\), while \(\cN\), endowed with the CR structure induced by \(\cM\), is called a Siegel CR manifold.
	
	We now introduce the spaces of entire functions associated with this geometric setting. To this end, define \(\rho:E\times F_\bbC\ni(\zeta,z)\mapsto\operatorname{Im}z-\Phi(\zeta)\in F\), so that \(\cM=\rho^{-1}(0)\). Given a non-empty compact convex subset \(K\) of \(\overline{\Lambda_+}\), we denote by \(H_K\) its supporting function,
	\[
		H_K(h):=
		\sup_{\lambda\in-K}\langle\lambda,h\rangle,
		\qquad h\in F.
	\]
	Following \cite[Definition~1.5]{CalziPeloso2022}, we denote by \(\widetilde{\cE}_K(E\times F_\bbC,\cN)\) the space of entire functions \(f\) such that, for every \(\varepsilon>0\), there exists \(C_\varepsilon>0\) satisfying
	\[
		|f(\zeta,z)|
		\leq
		C_\varepsilon
		\exp\!\left(
		C_\varepsilon
		\bigl(
		|\zeta|^2+|\operatorname{Re}z|
		\bigr)
		+
		H_{K+\overline{B}_{F'}(0,\varepsilon)}
		\bigl(
		\rho(\zeta,z)
		\bigr)
		\right)
	\]
	for every \((\zeta,z)\in E\times F_\bbC\).
	
	In analogy with the classical Euclidean setting, we consider those functions in \(\widetilde{\cE}_K(E\times F_\bbC,\cN)\) whose restrictions to \(\cM\) are \(L^p\)-integrable with respect to the natural measure induced by the Haar measure on \(\cN\). To be more precise, for a function \(f\) on \(E\times F_\bbC\), let \(f_0\) denote its restriction to \(\cM\), interpreted as a function on \(\cN\) through the canonical identification above, namely \(f_0(\zeta,x):=f\bigl(\zeta,x+i\Phi(\zeta)\bigr)\). For \(0<p\le\infty\), we define
	\[
		\PW{K}{p}(E\times F_\bbC,\cN)
		:=
		\left\{
		f\in\widetilde{\cE}_K(E\times F_\bbC,\cN):
		f_0\in L^p(\cN)
		\right\},
		\qquad
		\|f\|_{\PW{K}{p}(E\times F_\bbC,\cN)}
		:=
		\|f_0\|_{L^p(\cN)}.
	\]
	
	As in the Euclidean setting, these spaces admit a characterization in terms of Fourier transforms of their restrictions to \(\cN\). However, if \(n>0\), equivalently if \(\cN\) is not commutative, the required Fourier transform is the group Fourier transform. Moreover, in the present setting, the restrictions of holomorphic functions also satisfy the tangential Cauchy--Riemann equations induced by the CR structure of \(\cM\).
	
	More precisely, the CR structure on \(\cN\) is left-invariant and is generated by the left-invariant vector fields \(Z_v\), \(v\in E\), which coincide with the Wirtinger derivative \(\frac12(\partial_v-i\partial_{iv})\) at \((0,0)\). Explicitly,
	\[
		Z_v
		=
		\frac12(\partial_v-i\partial_{iv})
		+i\Phi(v,\cdot)\partial_F.
	\]
	Thus, by a CR function (or distribution) on \(\cN\), we mean a function of class \(C^1\) (or a distribution) such that \(\overline{Z_v}f=0\) for every \(v\in E\).
	
	For a compact subset \(K\) of \(F'\), we define
	\[
		\cO_K(\cN)
		:=
		\left\{
		f\in C^\infty(\cN)\cap\cS'(\cN):
		f\ \text{is CR and}\
		\supp\cF_F[f(\zeta,\cdot)]\subseteq K
		\ \text{for every }\zeta\in E
		\right\},
	\]
	where \(\cF_F\) denotes the Euclidean Fourier transform on \(F\), and set
	\[
		\PW{K}{p}(\cN)
		:=
		\cO_K(\cN)\cap L^p(\cN),
	\]
	endowed with the complete quasi-norm induced by \(L^p(\cN)\).
	
	The analogue of the classical Paley--Wiener theorem in this setting is provided by \cite[Theorem~1.10]{CalziPeloso2022}, which asserts that, for every compact convex subset \(K\) of \(\overline{\Lambda_+}\), the restriction map
	\[
		\PW{K}{p}(E\times F_\bbC,\cN)
		\ni f\longmapsto f_0\in\PW{K}{p}(\cN)
	\]
	is an isometric isomorphism; see also \cite[Section~3]{CalziPelosoCarlesonSampling} and \cite{Calzi} for the corresponding Paley--Wiener--Schwartz theorems. These are quasi-Banach spaces, Banach spaces when \(1\leq p\leq\infty\), and reproducing kernel Hilbert spaces when \(p=2\) (see \cite{CalziPeloso2022}).
	
	Observe that, when \(n=0\), the group \(\cN=F\) is abelian, \(\Lambda_+=F'\), and the CR condition is empty. Although for a symmetric convex body \(K\) the two notions of exponential type introduced above are not equivalent, since \(\cE_K(F_\bbC)\subsetneq\widetilde{\cE}_K(F_\bbC,F)\), they give rise to the same Paley--Wiener spaces, as follows from \cite[Theorem~1.10 and Proposition~2.5]{CalziPeloso2022}. See also \cite[Remark~3.1]{CalziPeloso2022} for a further weakening of the growth conditions. Thus, after identifying \(F\) with \(\bbR^m\), the spaces \(\PW{K}{p}(\cN)\) coincide with the classical Euclidean Paley--Wiener spaces introduced above. On the other hand, when \(n>0\), \(m=1\), and \(\Phi\) is the standard Hermitian form on \(\bbC^n\), the manifold \(\cM\) is the boundary of the Siegel upper half-space in \(\bbC^{n+1}\), and \(\cN\) is the classical Heisenberg group (see \cite{MonguzziPelosoSalvatori2022}).
	
	In \cite{CalziPeloso2022,CalziPelosoCarlesonSampling}, these spaces are denoted by \(\cB_K^p(E\times F_\bbC,\cN)\) and referred to as Bernstein spaces. In order to emphasize their connection with the classical Euclidean Paley--Wiener spaces, throughout this paper we instead use the notation \(\PW{K}{p}(\cN)\).
	
	\medskip
	
	The aim of the present paper is to investigate interpolation and sampling at critical density in this more general setting when \(1<p<\infty\). We recall their definitions for the
	full range \(0<p\leq\infty\). Let \(\Gamma\subset\cN\) be a uniformly separated sequence. Then the restriction operator
	\begin{align*}
		R_{\Gamma,K,p} : \PW{K}{p}(\cN) & \longrightarrow \ell^p(\Gamma) \\
		f & \longmapsto \left\{f(\gamma)\right\}_{\gamma\in\Gamma}
	\end{align*}
	is well-defined and bounded. For \(p<\infty\), this follows
	from the fact that the counting measure associated to
	\(\Gamma\) is a \(p\)-Carleson measure for \(\PW{K}{p}(\cN)\),
	see \cite[Corollary 4.9]{CalziPelosoCarlesonSampling},
	whereas for \(p=\infty\) it is immediate. We say that \(\Gamma\) is an interpolating sequence for
	\(\PW{K}{p}(\cN)\) if \(R_{\Gamma,K,p}\) is onto.
	In this case, its interpolation constant is the infimum
	of all \(M>0\) such that, for every \(a\in\ell^p(\Gamma)\),
	there exists \(f\in\PW{K}{p}(\cN)\) satisfying
	\(R_{\Gamma,K,p}f=a\) and
	\(\|f\|_{L^p(\cN)}\leq M\|a\|_{\ell^p(\Gamma)}\). We say that \(\Gamma\) is a sampling sequence for
	\(\PW{K}{p}(\cN)\) if \(R_{\Gamma,K,p}\) is bounded below,
	namely, if there exists \(A>0\) such that
	\[
		A\|f\|_{L^p(\cN)}
		\leq
		\|R_{\Gamma,K,p}f\|_{\ell^p(\Gamma)}
	\]
	for every \(f\in\PW{K}{p}(\cN)\). When \(\PW{K}{p}(\cN)\neq\{0\}\), the largest such \(A\) will be called the lower sampling constant of \(\Gamma\). A sequence that is both interpolating and sampling for \(\PW{K}{p}(\cN)\) is said to be completely interpolating.
	
	We now recall the definitions of upper and lower Beurling densities;
	see, e.g., \cite{Beurling1989,Landau1967,Romeroetal}. For a locally finite set \(\Gamma\subseteq\cN\), we define
	\[
		D^+(\Gamma)
		:=
		\limsup_{R\to\infty}\sup_{x\in\cN}
		\frac{\#\bigl(\Gamma\cap B(x,R)\bigr)}
		{|B(x,R)|}
		\qquad
		\text{and}
		\qquad
		D^-(\Gamma)
		:=
		\liminf_{R\to\infty}\inf_{x\in\cN}
		\frac{\#\bigl(\Gamma\cap B(x,R)\bigr)}
		{|B(x,R)|}.
	\]
	
	\medskip
	
	Before presenting our main results, we recall some relevant results from the literature. In the Euclidean setting, classical results on sampling in Paley--Wiener spaces on the
	real line go back to the works of Plancherel and Pólya \cite{PlancherelPolya}. They proved that, given \(0<\kappa\leq\kappa'\) and \(1<p<\infty\), there exist constants \(c_{p,\kappa,\kappa'}>0\) and \(C_{p,\kappa,\kappa'}>0\) such that
	\[
		c_{p,\kappa,\kappa'}\|f\|_{L^p(\bbR)}^p
		\leq
		\sum_{j\in\bbZ}
		\left|f\left(\frac{j\pi}{\kappa'}\right)\right|^p
		\leq
		C_{p,\kappa,\kappa'}\|f\|_{L^p(\bbR)}^p
	\]
	for every \(f\in\PW{[-\kappa,\kappa]}{p}(\bbR)\).
	When \(\kappa'=\kappa\), the lattice
	\((\pi/\kappa)\bbZ\) is, in fact, both sampling and interpolating
	for every \(1<p<\infty\). When \(p=2\), the
	classical Whittaker--Kotelnikov--Shannon sampling theorem
	(see~\cite{Shannon1949}) gives the exact identity
	\[
		\|f\|_{L^2(\bbR)}^2
		=
		\frac{\pi}{\kappa}
		\sum_{j\in\bbZ}
		\left|f\left(\frac{j\pi}{\kappa}\right)\right|^2.
	\]
	
	The more general problem of characterizing sampling and
	interpolating sets on the real line dates back to Beurling's work on balayage of Fourier--Stieltjes transforms and interpolation of bounded sequences; see \cite[pp.~341--365]{Beurling1989}. Given a uniformly separated set \(\Gamma\subseteq\bbR\) and a compact interval \(K\subseteq\bbR\) of positive length, Beurling characterized the sampling and interpolation properties of \(\Gamma\) for the Bernstein space \(\PW{K}{\infty}(\bbR)\) in terms of its lower and upper uniform densities. Namely, \(\Gamma\) is sampling if and only if
	\(D^-(\Gamma)>|K|/(2\pi)\), and interpolating if and only if
	\(D^+(\Gamma)<|K|/(2\pi)\).	By standard transfer arguments, these strict density inequalities	also yield sufficient conditions for sampling and interpolation in \(\PW{K}{p}(\bbR)\) for every \(1<p<\infty\). Unlike in the case \(p=\infty\), however, they are no longer necessary, since both sampling and interpolation may occur at
	critical density, as illustrated by the \((\pi/\kappa)\bbZ\) example above.
	
	In the one-dimensional setting with \(K\) an interval, much more is known beyond these density conditions. Lyubarskii and Seip \cite{LyubarskiiSeip1997} characterized completely interpolating sequences for \(\PW{K}{p}(\bbR)\), \(1<p<\infty\), in terms of Muckenhoupt's \((A_p)\) condition, while Ortega-Cerdà and Seip \cite{OrtegaCerdaSeip2002} obtained a characterization of sampling sequences in the Hilbertian case by means of de Branges' theory of Hilbert spaces of entire functions. For a systematic account of the classical theory and its connections with nonharmonic Fourier series, we refer to \cite[Chapter~VI]{Seip} and \cite{Young}.
	
	\medskip
	
	In higher-dimensional Euclidean spaces, the situation is more complicated. In his seminal paper \cite{Landau1967}, Landau established necessary density conditions for sampling and interpolation in \(\PW{K}{2}(\bbR^m)\) for any \(m\ge1\). More precisely, given a compact set \(K\subseteq\bbR^m\) and a uniformly separated set \(\Gamma\subseteq\bbR^m\), one has
	\[
		D^-(\Gamma)\geq\frac{|K|}{(2\pi)^m}
		\qquad\text{if \(\Gamma\) is sampling for \(\PW{K}{2}(\bbR^m)\),}
	\]
	and
	\[
		D^+(\Gamma)\leq\frac{|K|}{(2\pi)^m}
		\qquad\text{if \(\Gamma\) is interpolating for 		\(\PW{K}{2}(\bbR^m)\).}
	\]
	In contrast to the one-dimensional case with interval spectrum, these density conditions are in general insufficient, even when the inequalities are strict and the spectral set \(K\) is as simple as a square; see \cite[p.~122]{Seip}. Although various sufficient conditions and constructions of sampling
	and interpolating sets are available (see, e.g.,
	\cite{OlevskiiUlanovskii2012}), a general characterization of such sets in several variables is still lacking. These examples suggest that sufficient conditions formulated in terms of densities should also take into account the directional distribution of the points; see, for instance, the anisotropic notions of density used in
	\cite{OrtegaCerdaSeip1999} for \(\PW{[-\kappa,\kappa]}{\infty}(\bbC)\).
	
	The critical density behavior is still to be completely understood. In the one-dimensional case, an important step was taken by Seip \cite{Seip1995}, who proved that a sampling (respectively, interpolating) sequence for \(\PW{K}{2}(\bbR)\), where \(K\) is a compact interval of positive length, has critical density if and only if it admits a completely interpolating weak limit of its translates. Although Seip states his result for \(p=2\), the same method applies to
	\(\PW{K}{p}(\bbR)\) for every \(1<p<\infty\). His argument, however,
	relies on strictly one-dimensional techniques, such as division by
	complex linear factors, and has no direct analogue in several variables.
	
	More recently, Enstad and van Velthoven
	\cite{EnstadVanVelthovenCriticalDensity} extended Seip's result
	in the Hilbertian setting to arbitrary dimensions. To make this precise,
	given a measurable set \(K\subseteq\bbR^m\) of finite positive
	measure and a uniformly separated set \(\Gamma\subseteq\bbR^m\)
	which is sampling (respectively, interpolating) for
	\(\PW{K}{2}(\bbR^m)\), they proved that
	\[
		D^-(\Gamma)=\frac{|K|}{(2\pi)^m}
		\qquad
		\left(\text{respectively, }D^+(\Gamma)=\frac{|K|}{(2\pi)^m}\right)
	\]
	holds if and only if there exists a weak limit of translates
	of \(\Gamma\) which is completely interpolating for
	\(\PW{K}{2}(\bbR^m)\). 
	
	\medskip
	
	Returning to the setting of Siegel CR manifolds, we shall henceforth work exclusively with functions on \(\cN\), except in Section~3, where we briefly make use of their holomorphic extensions. We shall therefore omit the reference to \(\cN\) and simply write \(\PW{K}{p}\) instead of \(\PW{K}{p}(\cN)\). For a compact set
	\(K\subseteq\overline{\Lambda_+}\), the critical density is
	\[
		d_K
		:=
		\frac{2^{n-m}}{\pi^{n+m}}
		\int_K|\operatorname{Pf}(\lambda)|\,d\lambda,
	\]
	where \(|\operatorname{Pf}(\lambda)|\) is the determinant of the positive semidefinite hermitian form \(\scal{\lambda}{\Phi}\) with respect to the scalar product of \(E\). Indeed, when \(n=0\), we have \(d_K=|K|/(2\pi)^m\), and analogues of Landau's necessary density conditions hold for Paley--Wiener spaces on Siegel CR manifolds. More precisely, by the general density theorem of
	\cite{Romeroetal} (see also \cite[Proposition~5.18]{CalziPelosoCarlesonSampling}), if \(\Lambda\) is a sampling sequence for \(\PW{K}{2}\), then \(D^-(\Lambda)\geq d_K\). Similarly, applying the same general theorem, one obtains that every interpolating sequence for \(\PW{K}{2}\) satisfies \(D^+(\Lambda)\leq d_K\). Although these results concern the Hilbertian case, the transfer results established in Propositions~\ref{prop:interpolation-transfer} and~\ref{prop:sampling-transfer} allow us to extend the necessary
	density condition for interpolation to \(\PW{K}{p}\) for every
	\(1<p<\infty\), and the corresponding condition for sampling
	provided that \(K\) can be approximated from within by compact
	sets \(K_j\subseteq\operatorname{int}K\) such that
	\(d_{K_j}\to d_K\). This approximation property is automatically satisfied when \(K\) is convex. In analogy with the classical Euclidean setting, we are thus led to investigate the limiting situation in which equality holds in either of these density inequalities.
	
	\medskip
	
	Before stating our main results, we need to introduce one last definition. Given a locally finite sequence \(\Gamma\subseteq\cN\), we define its translation hull as the collection of all weak limits of its translates. Namely,
	\[
		W(\Gamma)
		:=
		\overline{\{u^{-1}\Gamma:u\in\cN\}},
	\]
	where the closure is taken with respect to the local Hausdorff convergence (see Section~\ref{sec:weak-limits}).
	
	\begin{thm}\label{thm:critical-interpolation}
		Let \(K\subseteq\Lambda_+\) be compact convex with non-empty interior, and let \(\Gamma\subseteq\cN\) be uniformly separated with critical upper density, that is, \(D^+(\Gamma) = d_K\). Then there exists an invariant ergodic Borel probability measure \(\mu_{\mathrm{up}}\) on \(W(\Gamma)\) with the following property: for every \(1<p<\infty\), if \(\Gamma\) is interpolating for \(\PW{K}{p}\), then every \(\Sigma\in\operatorname{supp}\mu_{\mathrm{up}}\) is completely interpolating for the same space.
	\end{thm}
	
	\begin{thm}\label{thm:critical-sampling}
		Let \(K\subseteq\Lambda_+\) be compact convex with non-empty interior, and let \(\Gamma\subseteq\cN\) be uniformly separated with critical lower density, that is, \(D^-(\Gamma) = d_K\). Then there exists an invariant ergodic Borel probability measure \(\mu_{\mathrm{low}}\) on \(W(\Gamma)\) with the following property: for every \(1<p<\infty\), if \(\Gamma\) is sampling for \(\PW{K}{p}\), then every \(\Sigma\in\operatorname{supp}\mu_{\mathrm{low}}\) is completely interpolating for the same space.
	\end{thm}
	
	The converses of the preceding results follow immediately
	from the necessary density conditions and the fact that \(D^-(\Gamma)\leq D^-(\Sigma)\leq D^+(\Sigma)\leq D^+(\Gamma)\) for every \(\Sigma\in W(\Gamma)\). Thus, fixed \(1<p<\infty\), an interpolating (respectively, sampling) sequence for \(\PW{K}{p}\)
	has critical upper (respectively, lower) density if and
	only if its translation hull contains a completely interpolating sequence for the same space. In particular, Theorems~\ref{thm:critical-interpolation} and~\ref{thm:critical-sampling} extend the results of
	Seip \cite{Seip1995} and Enstad and van Velthoven
	\cite{EnstadVanVelthovenCriticalDensity} to the present
	setting, while providing a stronger conclusion in terms
	of invariant ergodic measures on the translation hull.
	
	Notice that in our main results we consider compact sets \(K\subseteq\overline{\Lambda_+}\) satisfying \(\operatorname{dist}(K,\partial\Lambda_+)>0\). This condition is automatic in the Euclidean case \(n=0\), which is precisely the case in which \(\Lambda_+=F'\). When \(n>0\), however, \(\Lambda_+\) is a proper cone in \(F'\), so the condition is nontrivial. It will play an essential role below, in particular in the construction of suitable convolution identities on these spaces.
	
	\medskip
	
	Finally, we establish a necessary condition for the existence of completely interpolating sequences in \(\PW{K}{p}\) when \(p\in(1,\infty)\). This is a direct generalization of \cite[Theorem 5.1]{MateiMeyerOrtegaCerda2014}.
	
	\begin{thm}\label{thm:complete-interpolating-nec-cond}
		Let \(K\subseteq\Lambda_+\) be a compact convex subset with non-empty interior, and let \(p\in(1,\infty)\). If \(\PW{K}{p}\) admits a completely interpolating sequence, then \(\chi_K\) is a Fourier multiplier on \(L^p(F)\). 
	\end{thm}
	
	As a result, combining this with Theorems~\ref{thm:critical-interpolation} and~\ref{thm:critical-sampling}, we immediately obtain the following corollary.
	
	\begin{cor}\label{cor:strict-density-conditions}
		Let \(K\subseteq\Lambda_+\) be compact convex with non-empty interior, let \(p\in(1,\infty)\setminus\{2\}\), and let \(\Gamma\subseteq\cN\) be uniformly separated. Suppose that \(\chi_K\) is not a Fourier multiplier on \(L^p(F)\). Then the following necessary conditions hold:
		\begin{itemize}
			\item[(i)] if \(\Gamma\) is interpolating for \(\PW{K}{p}\), then \(D^+(\Gamma)<d_K\);
			\item[(ii)] if \(\Gamma\) is sampling for \(\PW{K}{p}\), then \(D^-(\Gamma)>d_K\).
		\end{itemize}
	\end{cor}
	
	We observe that, by \cite[Proposition~5.3]{CalziPeloso2022}, for every \(p\in(1,\infty)\), \(\chi_K\) is a Fourier multiplier on \(L^p(F)\) if and only if the orthogonal projection \(P_K\) of \(L^2(\cN)\) onto \(\PW{K}{2}\) extends to a bounded operator on \(L^p(\cN)\).
	
	By Fefferman's solution of the multiplier problem for the ball (see \cite{Fefferman1971}), if \(m\geq2\) and \(K\) is a closed Euclidean ball in \(F'\), then \(\chi_K\) is not a Fourier multiplier on \(L^p(F)\) for any \(p\in(1,\infty)\setminus\{2\}\). More generally, the same holds whenever there exists a two-dimensional affine subspace \(\pi\) of \(F'\) meeting the interior of \(K\) such that \(\partial K\cap\pi\) is locally the graph of a non-affine convex function of class \(C^1\) (cf.~\cite[Corollary~5.4]{CalziPeloso2022}). In either case, the strict density inequalities in Corollary~\ref{cor:strict-density-conditions} hold for every \(p\in(1,\infty)\setminus\{2\}\). In particular, if \(m\geq2\) and \(K\) has boundary of class \(C^1\), then the strict density inequalities in Corollary~\ref{cor:strict-density-conditions} hold for every \(p\in(1,\infty)\setminus\{2\}\). In the convex setting, this strengthens \cite[Corollary~5.1]{MateiMeyerOrtegaCerda2014}.
	
	In contrast, if \(K\) is polyhedral, then \(\chi_K\) is a Fourier multiplier on \(L^p(F)\) for every \(p\in(1,\infty)\), so that Corollary~\ref{cor:strict-density-conditions} does not apply.
	
	\medskip
	
	This paper is organized as follows. Section~\ref{sec:weak-limits} contains a brief review of weak limits of configurations, translation hulls, and invariant probability measures. In Section~\ref{sec:preliminary-properties}, we collect some basic properties of interpolation and sampling in Paley--Wiener spaces, together with a few results from Fourier analysis on \(\cN\) that will be used later. Section~\ref{sec:ergodic-measures} is devoted to the construction of ergodic measures on the hull of a configuration at critical density. In Section~\ref{sec:Hilbert-critical-density}, we establish two complementary rigidity results at critical density in the Hilbertian setting. Sections~\ref{sec:critical-interpolation} and~\ref{sec:critical-sampling} contain the proofs of our main results, based on ergodic arguments, randomization, and compactness. Finally, in Section~\ref{sec:complete-interpolating-nec-cond} we prove Theorem~\ref{thm:complete-interpolating-nec-cond}.
	
	\paragraph{{\bf Acknowledgments}}
	
	The author would like to thank his co-supervisor, Joaquim Ortega-Cerdà, for suggesting this problem and for many valuable discussions and suggestions, especially concerning the use of point-process methods. He is also grateful to his co-supervisor Marco Maria Peloso and to Mattia Calzi for their helpful insights and assistance with some of the calculations.
	
	\section{Weak Limits of Configurations}\label{sec:weak-limits}
	
	We begin this section by briefly recalling the notion of weak convergence of sets. We follow \cite[Section~4]{GOR}; the extension from the Euclidean setting to \(\cN\) is completely analogous. For \(X,Y\subseteq\cN\), define their Hausdorff distance by
	\[
	d_H(X,Y)
	:=
	\inf\left\{
	\varepsilon>0:
	X\subseteq YB(0,\varepsilon),\
	Y\subseteq XB(0,\varepsilon)
	\right\},
	\]
	Notice that \(d_H(X,Y)=0\) if and only if \(\overline X=\overline Y\). A sequence \((\Gamma_j)_{j\geq1}\) of subsets of \(\cN\) is said to converge weakly to \(\Gamma\subseteq\cN\), and we write \(\Gamma_j\xrightarrow{w}\Gamma\), if
	\[
	d_H\left(
	\bigl(\Gamma_j\cap\overline{B}_{\cN}(q,R)\bigr)
	\cup\partial\overline{B}_{\cN}(q,R),
	\bigl(\Gamma\cap\overline{B}_{\cN}(q,R)\bigr)
	\cup\partial\overline{B}_{\cN}(q,R)
	\right)
	\longrightarrow0
	\]
	for every \(q\in\cN\) and \(R>0\). As in the Euclidean case, weak convergence admits the following equivalent characterization.
	
	\begin{lem}[{cf.~\cite[Lemma~4.1]{GOR}}]
		\label{lem:weak-convergence-characterization}
		Let \(\Gamma,\Gamma_j\subseteq\cN\), \(j\geq1\). Then \(\Gamma_j\xrightarrow{w}\Gamma\) if and only if, for every \(R,\varepsilon>0\), there exists \(j_0\in\bbN\) such that
		\[
		\Gamma\cap B(0,R)
		\subseteq
		\Gamma_j B(0,\varepsilon),
		\qquad
		\Gamma_j\cap B(0,R)
		\subseteq
		\Gamma B(0,\varepsilon)
		\]
		for every \(j\geq j_0\).
	\end{lem}
	
	We now recall a simple consequence of Lemma~\ref{lem:weak-convergence-characterization}; see also \cite[Lemma 2.1]{EnstadVanVelthovenCriticalDensity}.
	
	\begin{lem}\label{lem:local-matching}
		Let \((\Gamma_j)_{j\geq1}\) and \(\Gamma\) be configurations in \(\cN\) with a common separation bound. Then \(\Gamma_j\xrightarrow{w}\Gamma\) if and only if, for every \(R>0\) such that
		\(\partial B(0,R)\cap\Gamma=\varnothing\), the following holds: for all sufficiently large \(j\), \(\#\bigl(\Gamma_j\cap B(0,R)\bigr)=\#\bigl(\Gamma\cap B(0,R)\bigr)\), and, writing \(\Gamma\cap B(0,R)=\{\gamma_1,\ldots,\gamma_N\}\), one may enumerate \(\Gamma_j\cap B(0,R)=\{\gamma_{j,1},\ldots,\gamma_{j,N}\}\) so that \(\gamma_{j,k}\to\gamma_k\) as \(j\to\infty\) for every \(1\leq k\leq N\).
	\end{lem}
	
	By \cite[Proposition~A.1]{BHP} and Lemma~\ref{lem:weak-convergence-characterization}, weak convergence coincides with the convergence induced by the Chabauty--Fell topology on the set of closed subsets of \(\cN\). For \(\delta>0\), let \(\sS_\delta(\cN)\) denote the set of all subsets \(\Sigma\subseteq\cN\) satisfying \(\operatorname{sep}(\Sigma)\geq\delta\), including the empty set,
	endowed with the topology of weak convergence. The following result is the noncommutative counterpart of \cite[Lemma~3.1]{OrtegaCerda2026} and follows from the general properties of the Chabauty--Fell topology recalled in \cite[Section~2.4]{BHP}.
	
	\begin{lem}[{cf.~\cite[Lemma 3.1]{OrtegaCerda2026}}]\label{lem:compact-separated-configurations}
		For every \(\delta>0\), the set \(\sS_\delta(\cN)\) is compact and metrizable, and the translation action
		\[
			\cN\times\sS_\delta(\cN)
			\longrightarrow
			\sS_\delta(\cN),
			\qquad
			(u,\Gamma)\longmapsto T_u\Gamma:=u^{-1}\Gamma,
		\]
		is jointly continuous.
	\end{lem}
	
	Let now \(\Gamma\subseteq\cN\) be separated, and fix \(0<\delta\leq\operatorname{sep}(\Gamma)\). The translation hull of \(\Gamma\) is defined by
	\[
		W(\Gamma)
		:=
		\overline{\{u^{-1}\Gamma:u\in\cN\}}^{\,w}.
	\]
	Since left translations and weak limits preserve the separation bound, \(W(\Gamma)\) is a closed, translation-invariant subset of \(\sS_\delta(\cN)\). It is therefore compact and metrizable, and the translation action on \(W(\Gamma)\) is jointly continuous. Since \(\sS_\delta(\cN)\) is metrizable, the elements of \(W(\Gamma)\) are precisely the weak limits of sequences of translates of \(\Gamma\). 
	
	For sequences in \(\sS_\delta(\cN)\), weak convergence also admits an equivalent description in terms of counting measures and amalgam spaces. Following \cite{GOR}, we consider the
	Wiener amalgam space \(W(C_0,L^1)\) consisting of all
	continuous functions \(f\colon\cN\to\bbC\) vanishing at infinity such that
	\[
		\|f\|_{W(C_0,L^1)}
		:=
		\int_\cN\sup_{v\in B(u,1)}|f(v)|\,du
		<\infty.
	\]
	Its dual space, denoted by \(W(\sM,L^\infty)\), consists
	of all complex Radon measures \(\mu\) on \(\cN\) such that
	\[
		\|\mu\|_{W(\sM,L^\infty)}
		:=
		\sup_{u\in\cN}|\mu|(B(u,1))
		<\infty,
	\]
	where \(|\mu|\) denotes the total variation measure of \(\mu\).
	We endow \(W(\sM,L^\infty)(\cN)\) with the weak-* topology
	\(\sigma\bigl(W(\sM,L^\infty),W(C_0,L^1)\bigr)\). If \(\mu_\Gamma:=\sum_{\gamma\in\Gamma}\delta_\gamma\), then
	\[
		\Gamma_j\xrightarrow{w}\Gamma
		\quad\Longleftrightarrow\quad
		\mu_{\Gamma_j}\longrightarrow\mu_\Gamma
		\quad\text{in }
		\sigma\bigl(W(\sM,L^\infty),W(C_0,L^1)\bigr).
	\]
	
	Let \(\bbP(W(\Gamma))\) denote the space of Borel probability measures on \(W(\Gamma)\). By the Riesz representation theorem, every \(\mu\in\bbP(W(\Gamma))\) is identified with the positive linear functional \(C(W(\Gamma))\ni F\longmapsto\int_{W(\Gamma)}F\,d\mu\), whose norm equals \(\mu(W(\Gamma))=1\). Thus,
	\[
		\bbP(W(\Gamma))
		=
		\left\{
		\mu\in C(W(\Gamma))^*:
		\mu(F)\geq0\text{ for every }F\geq0,\quad
		\mu(\mathbf1)=1
		\right\}.
	\]
	We endow \(\bbP(W(\Gamma))\) with the weak-* topology inherited from \(C(W(\Gamma))^*\). Explicitly, \(\mu_j\stackrel{*}{\rightharpoonup}\mu\) if and only if \(\int_{W(\Gamma)}F\,d\mu_j\to\int_{W(\Gamma)}F\,d\mu\) for every \(F\in C(W(\Gamma))\). The space \(\bbP(W(\Gamma))\) is convex and weak-* closed in the unit ball of \(C(W(\Gamma))^*\), and hence weak-* compact by the Banach--Alaoglu theorem. Moreover, since \(W(\Gamma)\) is compact and metrizable, \(C(W(\Gamma))\) is separable, so the weak-* topology on \(\bbP(W(\Gamma))\) is metrizable. Let
	\[
		\bbP_{\mathrm{inv}}(W(\Gamma))
		:=
		\left\{
		\mu\in\bbP(W(\Gamma)):
		(T_u)_*\mu=\mu
		\text{ for every }u\in\cN
		\right\},
	\]
	where \((T_u)_*\mu\) denotes the push-forward measure. Since the translation action on \(W(\Gamma)\) is continuous, the condition \((T_u)_*\mu=\mu\) is weak-* closed for every \(u\in\cN\). Therefore, \(\bbP_{\mathrm{inv}}(W(\Gamma))\) is a closed convex subset of \(\bbP(W(\Gamma))\), and is consequently compact and metrizable.
	
	\section{Auxiliary Results}\label{sec:preliminary-properties}
	
	In this section, we collect some technical auxiliary results which will be used later throughout this paper. We first establish two density results involving Schwartz functions. Then, we collect some basic properties of interpolation and sampling in Paley--Wiener spaces, including transfer results and stability under weak limits.
	
	\subsection{Density of Schwartz Functions}
	
	We begin by recalling some facts from Fourier analysis on \(\cN\) concerning smooth spectral multipliers, which will be used to establish the two density results below. Since reviewing the underlying theory would be too lengthy and lies beyond the scope of this paper, we state only the consequences needed in the sequel. For further details on Fourier analysis on \(\cN\), we refer the reader to \cite{Calzi,CalziPeloso2021,CalziPeloso2022}. 
	
	We shall use \cite[Proposition~2.7]{CalziPeloso2022} to construct smooth spectral multipliers. Namely, for every \(\eta\in C_c^\infty(\Lambda_+)\), there exists a kernel
	\(\tau_\eta\in\cS(\cN)\cap\cO_{\supp\eta}(\cN)\).
	The associated convolution operator \(T_\eta g:=g*\tau_\eta\)
	is bounded on \(L^r(\cN)\) for every \(1\leq r\leq\infty\),
	maps \(\cS(\cN)\) continuously into itself, and takes values
	in \(\cO_{\supp\eta}(\cN)\) whenever \(g\in L^r(\cN)\).
	Moreover, the inversion formula in
	\cite[Proposition~2.7]{CalziPeloso2022} gives
	\[
		\tau_\eta^*=\tau_{\overline\eta},
		\qquad
		\tau_\eta^*(u):=\overline{\tau_\eta(u^{-1})}.
	\]
	Thus \(T_\eta\) and \(T_{\overline\eta}\) are adjoint to each
	other with respect to the \(L^r\)-\(L^{r'}\) duality, so that
	\(T_\eta\) is symmetric whenever \(\eta\) is real-valued.
	
	Finally, if \(g\in\cO_L(\cN)\) for some compact set
	\(L\subseteq\Lambda_+\), then
	\[
		\cF_F\left[(T_\eta g)(\zeta,\cdot)\right]
		=
		\eta\,\cF_F\left[g(\zeta,\cdot)\right]
	\]
	in \(\cS'(F')\) for every \(\zeta\in E\) (see also the proof
	of \cite[Theorem~1.18]{CalziPeloso2022}).
	In particular, \(T_\eta g=g\) whenever \(\eta\equiv1\)
	on a neighbourhood of \(L\).
	
	We first introduce a spectral enlargement. Namely, if \(K\) is a compact subset of \(\overline{\Lambda_+}\) and \(\varepsilon>0\), then we set \(K_{\varepsilon}:=K+(\overline{B}_{F'}(0,\varepsilon)\cap\overline{\Lambda_+})\).
	
	As an immediate consequence, we obtain the following result.
	
	\begin{lem}\label{lem:uniform-convolution-identity}
		Let \(K\) be a compact subset of \(\Lambda_+\).
		Then there exist \(\varepsilon_0>0\) and
		\(\eta\in C_c^\infty(\Lambda_+)\) such that, setting \(\tau:=\tau_\eta=\cF_\cN^{-1}\eta\in\cS(\cN)\cap\cO_{\supp\eta}(\cN)\), we have
		\[
		f*\tau=f,
		\qquad
		f\in\cO_{K_\varepsilon}(\cN),
		\qquad
		0<\varepsilon\leq\varepsilon_0.
		\]
	\end{lem}
	
	\begin{proof}
		Choose \(\varepsilon_0>0\) such that
		\(K_{\varepsilon_0}\Subset\Lambda_+\), and take
		\(\eta\in C_c^\infty(\Lambda_+)\) such that
		\(\eta\equiv1\) on a neighbourhood of
		\(K_{\varepsilon_0}\).
		Since \(K_\varepsilon\subseteq K_{\varepsilon_0}\)
		for every \(0<\varepsilon\leq\varepsilon_0\),
		the preceding multiplier identity gives the assertion.
	\end{proof}
	
	Finally, we recall the definition of the spectrum of a function in \(L^p(\cN)\) (see \cite[Definition 1.16]{CalziPeloso2022}). Let \(p\in(1,\infty)\). A function \(f\in L^p(\cN)\) is said to have bounded spectrum if \(f\in\cO_K(\cN)\) for some compact subset \(K\) of \(F'\). In this case, its spectrum is defined by
	\[
		\operatorname{sp}(f)
		:=
		\bigcap\left\{K:K\text{ is a compact subset of }F',\ 	f\in\cO_K(\cN)\right\}
		=
		\overline{\bigcup_{\zeta\in 			E}\supp\bigl(\cF_F[f(\zeta,\cdot)]\bigr)}.
	\]
	
	We can now establish our first density result.
	
	\begin{lem}\label{lem:Schwartz-PWKp}
		Let \(K\subseteq\Lambda_+\) be compact and convex with
		non-empty interior, and let \(1<p<\infty\). Then
		\(\cS(\cN)\cap\PW{K}{p}\) is dense in \(\PW{K}{p}\).
	\end{lem}
	
	\begin{proof}
		For \(t>0\), denote by \(\delta_t\) the anisotropic dilation
		\(\delta_t(\zeta,x)=(t^{1/2}\zeta,tx)\). Choose a compact set \(J\subseteq\operatorname{int}K\) with nonempty interior and a CR function \(\psi\in\cS(\cN)\) such that \(\psi(0)=1\) and \(\operatorname{sp}(\psi)\subseteq J\). Such a function may be obtained by normalizing the kernel \(\tau_\eta\) associated with a nonzero, nonnegative function \(\eta\in C_c^\infty(\operatorname{int}J)\).
		
		Fix \(f\in\PW{K}{p}\) and, for \(0<t<1\), define \(f_t:=(f\circ\delta_{1-t})(\psi\circ\delta_t)\). Since dilations and pointwise multiplication preserve the CR condition, \(f_t\) is CR. Moreover, the convexity of \(K\) implies \(\operatorname{sp}(f_t)\subseteq(1-t)K+tJ\subseteq\operatorname{int}K\).
		
		We now show that \(f_t\in\cS(\cN)\). By proposition~\ref{lem:uniform-convolution-identity}, there exists \(\tau\in\cS(\cN)\) such that \(f=f*\tau\). For every left-invariant differential operator \(D\), we have \(Df=f*(D\tau)\), so that Hölder's inequality
		gives \(\|Df\|_{L^\infty(\cN)}\leq\|f\|_{L^p(\cN)}\|D\tau\|_{L^{p'}(\cN)}\). Since the Euclidean partial derivatives can be expressed in terms of left-invariant differential operators with polynomial coefficients, all the Euclidean derivatives of \(f\), and hence of \(f\circ\delta_{1-t}\), have at most polynomial growth. On the other hand, \(\psi\circ\delta_t\in\cS(\cN)\). Leibniz's rule therefore implies that \(f_t\in\cS(\cN)\cap\PW{K}{p}\).
		
		Finally, we have
		\[
		\|f_t-f\|_{L^p(\cN)}
		\leq
		\|\psi\|_{L^\infty(\cN)}
		\|f\circ\delta_{1-t}-f\|_{L^p(\cN)}
		+
		\|f(\psi\circ\delta_t-1)\|_{L^p(\cN)}.
		\]
		The first term tends to zero as \(t\to0^+\) by the strong continuity of dilations in \(L^p(\cN)\), while the second tends to zero by the dominated convergence theorem.
	\end{proof}
	
	We next establish an analogous density result for the annihilator of \(\PW{K}{p}\) in \(L^{p'}(\cN)\) when \(1<p<\infty\). If \(K\Subset\Lambda_+\) is compact and convex with nonempty interior, we define
	\[
		Z_{p'}
		:=
		\left\{
		g\in L^{p'}(\cN):
		\langle f,g\rangle=0
		\text{ for every }f\in\PW{K}{p}
		\right\},
	\]
	where \(\scal{\cdot}{\cdot}\) denotes the usual duality pairing between \(L^p(\cN)\) and \(L^{p'}(\cN)\).
	
	\begin{lem}\label{lem:cr-annihilator-density}
		\(\cS(\cN)\cap Z_{p'}\) is dense in \(Z_{p'}\). Moreover, if \(\Delta\subseteq\cN\) is uniformly separated,
		\(c\in\ell^{p'}(\Delta)\) is finitely supported, and
		\[
		\ell_{\Delta,c}(f)
		:=
		\sum_{\gamma\in\Delta}
		f(\gamma)\overline{c_\gamma},
		\qquad f\in\PW{K}{p},
		\]
		then \(\|\ell_{\Delta,c}\|_{(\PW{K}{p})^*}=\inf\left\{\|\phi\|_{L^{p'}(\cN)}: \phi\in\cS(\cN), \langle f,\phi\rangle=\ell_{\Delta,c}(f) \text{ for every }f\in\PW{K}{p}\right\}\).
	\end{lem}
	
	Let \(\Delta\subseteq\cN\) be uniformly separated, let \(c\in\ell^{p'}(\Delta)\) be finitely supported, and let \(\tau\in\cS(\cN)\) be as in Lemma~\ref{lem:uniform-convolution-identity}. Setting \(\Phi_{\Delta,c}:=\sum_{\delta\in\Delta} c_\delta\overline{\tau(\cdot^{-1}\delta)}\), we obtain a representative of \(\ell_{\Delta,c}\) belonging to \(\cS(\cN)\).
	
	\begin{proof}
		Fix \(g\in Z_{p'}\). Choose a real function \(\vartheta\in C_c^\infty(\Lambda_+)\) such that \(\vartheta\equiv1\) on a neighborhood of \(K\), let \(\tau_\vartheta\in\cS(\cN)\) be the corresponding smooth spectral multiplier kernel, and set \(T_\vartheta h:=h*\tau_\vartheta\). By the smooth spectral multiplier result recalled above, \(T_\vartheta\) is bounded on \(L^{p'}(\cN)\), preserves \(\cS(\cN)\), satisfies \(T_\vartheta h\in\cO_{\supp\vartheta}(\cN)\) for every \(h\in L^{p'}(\cN)\), and, since \(\vartheta\) is real, is symmetric with respect to the \(L^p\)-\(L^{p'}\) duality. Moreover, \(T_\vartheta f=f\) for every \(f\in\PW{K}{p}\). Hence, for every \(f\in\PW{K}{p}\), \(\langle f,T_\vartheta g\rangle=\langle T_\vartheta f,g\rangle=\langle f,g\rangle=0\) and \(\langle f,(I-T_\vartheta)g\rangle=\langle(I-T_\vartheta)f,g\rangle=0\). Thus \(T_\vartheta g,(I-T_\vartheta)g\in Z_{p'}\).
		
		Choose \((g_\nu)_\nu\subseteq\cS(\cN)\) such that \(g_\nu\to g\) in \(L^{p'}(\cN)\). Then \((I-T_\vartheta)g_\nu\to(I-T_\vartheta)g\) in \(L^{p'}(\cN)\), while \((I-T_\vartheta)g_\nu\in\cS(\cN)\cap Z_{p'}\). It remains to approximate \(g_1:=T_\vartheta g\), which belongs to \(\cO_{\supp\vartheta}(\cN)\cap Z_{p'}\).
		
		Testing \(g_1\) against the translates \(\cL_u\tau_\eta\)\footnote{Here and throughout, \(\cL_u f:=f(u^{-1}\cdot)\) denotes the left translation of \(f\) by \(u\in\cN\).}, with \(\eta\in C_c^\infty(\operatorname{int}K)\) real-valued, and using the spectral multiplier property of \(\tau_\eta\), we obtain \(\operatorname{sp}(g_1)\cap\operatorname{int}K=\varnothing\). Consequently, setting \(L:=\operatorname{sp}(g_1)\), we have \(L\subseteq\supp\vartheta\setminus\operatorname{int}K\Subset\Lambda_+\).
		
		Fix \(a\in\operatorname{int}K\), and let \(h\) be the Minkowski functional of \(K-a\), so that \(K-a=\{\lambda\in F':h(\lambda)\leq1\}\). Since \(K-a\) is a compact convex neighborhood of \(0\), the function \(h\) is positively homogeneous, subadditive and globally Lipschitz; let \(C>0\) be a Lipschitz constant. Since \(K\Subset\Lambda_+\), there exists \(\delta>0\) such that \(b_\xi:=a+(1+\delta)(\xi-a)\in\Lambda_+\) for every \(\xi\in\partial K\). Choose \(r_0<\delta/(2C(1+\delta))\). Thus, if \(\xi\in\partial K\), and \(\lambda\in B(\xi,r_0)\setminus\operatorname{int} K\), then we can easily see that \((1-t)\lambda+tb_\xi\notin K\) when \(0<t<1\).
		
		By compactness of \(L\cap\partial K\), choose \(\xi_1,\ldots,\xi_N\in\partial K\) such that the sets \(U_j:=B(\xi_j,r_0)\), \(1\leq j\leq N\), cover \(L\cap\partial K\). Choose an open set \(U_0\) such that \(L\setminus\bigcup_{j=1}^NU_j\subseteq U_0\), \(\overline{U_0}\cap K=\varnothing\), and \(\overline{U_0}\Subset\Lambda_+\). Let \((\eta_j)_{j=0}^N\subseteq C_c^\infty(\Lambda_+)\) be a partition of unity on a neighborhood of \(L\), subordinate to \((U_j)_{j=0}^N\), and set \(v_j:=T_{\eta_j}g_1\). We obtain
		\[
		g_1=\sum_{j=0}^Nv_j,
		\qquad
		\operatorname{sp}(v_j)
		\subseteq
		L\cap\supp\eta_j,
		\]
		with \(\operatorname{sp}(v_0)\Subset\Lambda_+\setminus K\), and \(\operatorname{sp}(v_j)\subseteq U_j\setminus\operatorname{int}K\) for \(1\leq j\leq N\).
		
		For \(1\leq j\leq N\), define
		\[
		v_{j,t}(\zeta,x):=e^{it\langle b_{\xi_j},x\rangle-t\langle 	b_{\xi_j},\Phi(\zeta)\rangle}
		v_j(\sqrt{1-t}\,\zeta,(1-t)x),
		\] 
		and set \(v_{0,t}:=v_0\). It is easy to see that \(v_{j,t}\) is still CR, \(v_{j,t}\to v_j\) in \(L^{p'}(\cN)\) as \(t\rightarrow 0^+\), and
		\[
		\operatorname{sp}(v_{j,t})
		\subseteq
		(1-t)\operatorname{sp}(v_j)+tb_{\xi_j}.
		\]
		The preceding estimate for the Minkowski functional shows that \(\operatorname{sp}(v_{j,t})\cap K=\varnothing\) for \(1\leq j\leq N\). After decreasing \(t>0\), if necessary, all these spectral sets are compactly contained in \(\Lambda_+\). Hence, setting \(v_t:=v_0+\sum_{j=1}^Nv_{j,t}\), one has \(v_t\to g_1\) in \(L^{p'}(\cN)\) as \(t\rightarrow 0^+\), and, for every sufficiently small \(t>0\), there exists a compact set \(L_t\Subset\Lambda_+\setminus K\) such that \(\operatorname{sp}(v_t)\subseteq L_t\).
		
		For every sufficiently small \(t>0\), choose a real function \(\vartheta_t\in C_c^\infty(\Lambda_+)\) such that
		\(\vartheta_t\equiv1\) on a neighborhood of \(K\) and
		\(\supp\vartheta_t\cap L_t=\varnothing\). By the spectral multiplier property, \(T_{\vartheta_t}f=f\) for every \(f\in\PW{K}{p}\), while
		\(T_{\vartheta_t}v_t=0\). Consequently, \(\langle f,v_t\rangle=\langle T_{\vartheta_t}f,v_t\rangle=\langle f,T_{\vartheta_t}v_t\rangle=0\) for every \(f\in\PW{K}{p}\), so that \(v_t\in Z_{p'}\). Fix such a \(t>0\) and choose a sequence
		\((w_\nu)_\nu\subseteq\cS(\cN)\) converging to \(v_t\)
		in \(L^{p'}(\cN)\). Arguing as above, we have
		\((I-T_{\vartheta_t})w_\nu\in\cS(\cN)\cap Z_{p'}\)
		for every \(\nu\). Moreover, by the boundedness of
		\(T_{\vartheta_t}\) on \(L^{p'}(\cN)\),
		\[
		(I-T_{\vartheta_t})w_\nu
		\longrightarrow
		(I-T_{\vartheta_t})v_t=v_t
		\]
		in \(L^{p'}(\cN)\). Thus \(v_t\) belongs to the closure of \(\cS(\cN)\cap Z_{p'}\) in \(L^{p'}(\cN)\). Since \(v_t\to g_1\) in \(L^{p'}(\cN)\) as \(t\rightarrow0^+\), the same holds for \(g_1\).
		
		The second statement is an immediate consequence of the Hahn--Banach theorem and the density just proved.
	\end{proof}
	
	\subsection{Transfer and Stability of Interpolation and Sampling}
	
	We first establish two transfer results relating interpolation and sampling properties for different exponents, at the expense of a suitable modification of the spectral set. We then investigate the stability of these properties under weak convergence of configurations. Although these results are essentially \textit{folklore} in the Euclidean setting, we record their generalizations for completeness. Since the proofs closely follow the classical arguments, we include only the essential steps.
	
	\begin{prop}\label{prop:interpolation-transfer}
		Let \(p,q\in(1,\infty)\), \(K\subseteq\overline{\Lambda_+}\) be compact, \(\varepsilon>0\), and let \(\Gamma\subseteq\cN\) be a separated sequence. If \(\Gamma\) is interpolating for \(\PW{K}{p}\), then \(\Gamma\) is interpolating for \(\PW{K_\varepsilon}{q}\).
	\end{prop}
	
	\begin{proof}
		Since \(R_{\Gamma,K,p}:\PW{K}{p}\to\ell^p(\Gamma)\) is bounded and onto, the open mapping theorem yields \(C>0\) and a family \((f_\gamma)_{\gamma\in\Gamma}\subseteq\PW{K}{p}\) such that \(\|f_\gamma\|_{L^p(\cN)}\leq C\) and \(f_\gamma(\gamma')=\delta_{\gamma,\gamma'}\) for every \(\gamma,\gamma'\in\Gamma\). Fix \(\psi\in\cS(\cN)\cap\PW{\{0\}_\varepsilon}{1}\)
		such that \(\psi(0,0)=1\). Arguing as in the proof of \cite[Theorem~4.10]{CalziPelosoCarlesonSampling}, the Plancherel--Pólya inequality (see \cite[Theorem 1.7]{CalziPeloso2022}) and the uniform bounds for \((f_\gamma)_{\gamma\in\Gamma}\) show that
		\[
			I_{q}c
			:=
			\sum_{\gamma\in\Gamma}
			c_\gamma f_\gamma\cL_\gamma\psi,
			\qquad c\in\ell^{q}(\Gamma),
		\]
		defines a continuous operator \(I_{q}:\ell^{q}(\Gamma)\to\PW{K_\varepsilon}{q}\). The series converges locally uniformly in the holomorphic realization and in \(L^{q}(\cN)\) on the boundary. Since \(R_{\Gamma,K_\varepsilon,q}I_{q}=\operatorname{Id}_{\ell^{q}(\Gamma)}\), \(\Gamma\) is interpolating for \(\PW{K_\varepsilon}{q}\).\footnote{This very argument actually shows that \(\Gamma\) is strongly interpolating for \(\PW{K_\varepsilon}{q}\), that is, \(R_{\Gamma,K_\varepsilon,q}\) admits a bounded linear section. We are not going to use this property.}
	\end{proof}
	
	\begin{prop}\label{prop:sampling-transfer}
		Let \(p,q\in(1,\infty)\), let \(K\subseteq\overline{\Lambda_+}\) be compact, let
		\(\varepsilon>0\), and let \(\Gamma\subseteq\cN\) be a
		separated sequence. If \(\Gamma\) is a sampling sequence for \(\PW{K_\varepsilon}{p}\), then \(\Gamma\) is a sampling sequence for \(\PW{K}{q}\).
	\end{prop}
	
	\begin{proof}
		Write \(\varepsilon=\varepsilon_1+\varepsilon_2\), with \(\varepsilon_1,\varepsilon_2>0\). Since \(K_\varepsilon=K_{\varepsilon_1+\varepsilon_2}=(K_{\varepsilon_1})_{\varepsilon_2}\) and \(\mu_\Gamma\) is
		a \(p\)-sampling measure for \(\PW{K_\varepsilon}{p}=\PW{(K_{\varepsilon_1})_{\varepsilon_2}}{p}\), the first part of
		\cite[Proposition~5.17]{CalziPelosoCarlesonSampling}, applied with \(K_{\varepsilon_1}\) and \(\varepsilon_2\) in place of \(K\) and \(\varepsilon\), respectively, shows that the
		canonical inclusion \(\PW{K_{\varepsilon_1}}{\infty}\rightarrow L^\infty(\mu_\Gamma)\) is an isomorphism onto its image. Applying the second part of
		\cite[Proposition~5.17]{CalziPelosoCarlesonSampling}, now with exponent \(q\), compact set \(K\), and parameter \(\varepsilon_1\), we conclude that \(\mu_\Gamma\) is a (strongly) \(q\)-sampling measure for \(\PW{K}{q}\).
	\end{proof}
	
	We now turn to the stability of interpolation and sampling under weak convergence of configurations. We begin with interpolation, for which we first recall a compactness property of Paley--Wiener spaces. In what follows, we shall briefly make use of the holomorphic extensions of functions in \(\PW{K}{p}\).
	
	\begin{lem}
		\label{lem:compactness-BK-infty}
		Let \(K\subseteq\overline{\Lambda_+}\) be compact and convex,
		and let
		\((F_j)_{j\geq1}\subseteq\PW{K}{\infty}(E\times F_\bbC,\cN)\)
		satisfy \(\|(F_j)_0\|_{L^\infty(\cN)}\leq C\) for some
		constant \(C>0\) and every \(j\geq1\). Then there exist a
		subsequence \((F_{j_\ell})_{\ell\geq1}\) and a function
		\(F\in\PW{K}{\infty}(E\times F_\bbC,\cN)\) such that
		\(F_{j_\ell}\to F\) locally uniformly on \(E\times F_\bbC\)
		and \(\|F_0\|_{L^\infty(\cN)}\leq C\).
	\end{lem}
	
	\begin{proof}
		The Plancherel--Pólya inequality gives a uniform bound for
		\((F_j)\) on every compact subset of \(E\times F_\bbC\).
		Montel's theorem therefore yields a subsequence, still denoted by
		\((F_j)\), converging locally uniformly to some
		\(F\in\operatorname{Hol}(E\times F_\bbC)\). In particular,
		\((F_j)_0\to F_0\) pointwise on \(\cN\), and hence
		\(\|F_0\|_{L^\infty(\cN)}\leq C\). The Plancherel--Pólya inequality also passes to the limit and gives
		\(|F(\zeta,z)|\leq Ce^{H_K(\rho(\zeta,z))}\). Thus
		\(F\in\widetilde{\cE}_K(E\times F_\bbC,\cN)\), and hence
		\(F\in\PW{K}{\infty}(E\times F_\bbC,\cN)\).
	\end{proof}
	
	The preceding compactness result allows us to establish the stability of interpolation under weak convergence of configurations.
	
	\begin{prop}
		\label{prop:interpolation-weak-limits}
		Let \(K\subseteq\overline{\Lambda_+}\) be compact,
		let \(0<p\leq\infty\), and let \(\Gamma\subseteq\cN\) be an
		interpolating set for \(\PW{K}{p}\). Then every
		\(\Delta\in W(\Gamma)\) is interpolating with
		interpolation constant at most that of \(\Gamma\).
	\end{prop}
	
	\begin{proof}
		Fix \(\Delta\in W(\Gamma)\) and choose a sequence
		\((u_j)_j\subseteq\cN\) such that \(T_{u_j}\Gamma\xrightarrow{w}\Delta\).
		If \(\Delta=\varnothing\), the assertion is trivial.
		Otherwise, let \(\Delta=\{\delta_s:s\in J\}\), where
		\(J\subseteq\bbN\) is possibly finite. By local matching
		(Lemma~\ref{lem:local-matching}) and a diagonal argument, passing
		to a subsequence, we may choose distinct points
		\(\delta_{s,j}\in T_{u_j}\Gamma\), \(s\in J\cap\{1,\ldots,j\}\),
		such that \(\delta_{s,j}\to\delta_s\) for every \(s\in J\).
		
		Fix \(M>M_\Gamma\) and \(a=(a_s)_{s\in J}\in\ell^p(J)\), and
		prescribe the values \(a_s\) at \(\delta_{s,j}\) for
		\(s\in J\cap\{1,\ldots,j\}\), extending the data by zero on the
		remaining points of \(T_{u_j}\Gamma\). By translation invariance
		and the interpolation hypothesis, there exists
		\(f_j\in\PW{K}{p}\) such that
		\(f_j(\delta_{s,j})=a_s\) for every \(s\in J\cap\{1,\ldots,j\}\)
		and \(\|f_j\|_{L^p(\cN)}\leq M\|a\|_{\ell^p(J)}\).
		
		Since \(\PW{K}{p}\subseteq\PW{\operatorname{conv}K}{p}\),
		we may consider the holomorphic extension
		\(F_j\in\PW{\operatorname{conv}K}{p}(E\times F_\bbC,\cN)\)
		of \(f_j\). The continuous embedding
		\(\PW{K}{p}\hookrightarrow\PW{K}{\infty}\) and
		Lemma~\ref{lem:compactness-BK-infty}, applied to
		\(\operatorname{conv}K\), yield a subsequence,
		still denoted by \((F_j)_j\), converging locally uniformly to
		some \(F\in\PW{\operatorname{conv}K}{\infty}
		(E\times F_\bbC,\cN)\). Writing \(f:=F_0\), we obtain
		\[
		f(\delta_s)
		=
		\lim_{j\to\infty}f_j(\delta_{s,j})
		=
		a_s,
		\qquad s\in J.
		\]
		Fatou's lemma gives
		\(\|f\|_{L^p(\cN)}\leq M\|a\|_{\ell^p(J)}\) when \(p<\infty\),
		and the same estimate follows directly from pointwise convergence
		when \(p=\infty\). Moreover, for every fixed \(\zeta\in E\), the functions \(f_j(\zeta,\cdot)\) converge to \(f(\zeta,\cdot)\) in
		\(\cS'(F)\), by local uniform convergence and their common
		\(L^\infty\)-bound. Since \(\supp\cF_F[f_j(\zeta,\cdot)]\subseteq K\) for every \(j\), we obtain \(\supp\cF_F[f(\zeta,\cdot)]\subseteq K\). Thus \(f\in\cO_K(\cN)\), and hence \(f\in\PW{K}{p}\). Since \(M>M_\Gamma\) was arbitrary, we conclude that \(\Delta\) is interpolating with interpolation constant at most \(M_\Gamma\).
	\end{proof}
	
	Actually, the same argument gives the following more general statement. If \((\Delta_j)_j\subseteq\sS_\delta(\cN)\) is a sequence of interpolating configurations for \(\PW{K}{p}\) with a common interpolation bound and \(\Delta_j\xrightarrow{w}\Delta\), then \(\Delta\) is interpolating with the same bound. Indeed, in the proof above the fact that the approximating configurations are translates of a fixed set is used only to obtain a common interpolation bound.
	
	To establish the corresponding stability result for sampling, we first investigate the relationship between Paley--Wiener spaces and Wiener amalgam spaces. To this end, we endow \(E\times F_\bbC\) with the distance
	\[
		\tilde{d}\big((\zeta,z),(\zeta',z')\big)
		:=
		\max\left\{
		d\big((\zeta,\Re z),(\zeta',\Re z')\big),
		|\rho(\zeta,z)-\rho(\zeta',z')|^\theta
		\right\}.
	\]
	
	\begin{lem}\label{lem:PW-Amalgam}
		Let \(K\subseteq\overline{\Lambda_+}\) be compact
		and fix \(0<p<\infty\). Then, for every \(f\in\PW{K}{p}\), we have \(|f|^p\in W(C_0,L^1)\). Moreover,
		\[
			\big\||f|^p\big\|_{W(C_0,L^1)}
			\lesssim \|f\|_{L^p(\cN)}^p.
		\]
	\end{lem}
	
	\begin{proof}
		Since \(\PW{K}{p}\subseteq\PW{\operatorname{conv}K}{p}\),
		we may assume without loss of generality that \(K\) is convex. Let \(F\in\PW{K}{p}(E\times F_\bbC,\cN)\) be such that \(F_0=f\). By the submean inequality for the plurisubharmonic function \(|F|^p\) and the definition of \(\widetilde d\), there exists \(\eta>1\) such that, for every \(u\in\cN\),
		\[
			\sup_{v\in B(u,1)}|f(v)|^p
			\lesssim
			\int_{B_F(0,\eta^{1/\theta})}
			\int_{B(u,\eta)}|F_h(w)|^p\,dw\,dh,
		\]
		where \(F_h(\zeta,x):=F(\zeta,x+i\Phi(\zeta)+ih)\). Integrating over \(\cN\) and applying Tonelli's theorem, we obtain
		\[
		\begin{aligned}
			\int_{\cN}\sup_{v\in B(u,1)}|f(v)|^p\,du
			&\lesssim
			|B(0,\eta)|
			\int_{B_F(0,\eta^{1/\theta})}
			\|F_h\|_{L^p(\cN)}^p\,dh\\
			&\leq
			|B(0,\eta)|\,\|f\|_{L^p(\cN)}^p
			\int_{B_F(0,\eta^{1/\theta})}e^{pH_K(h)}\,dh\\
			&\lesssim
			\|f\|_{L^p(\cN)}^p,
		\end{aligned}
		\]
		where the last two inequalities follow from the Plancherel--Pólya inequality \cite[Theorem~1.7]{CalziPeloso2022} and the continuity of \(H_K\). Since \(f\in C_0(\cN)\) by \cite[Theorem~3.2]{CalziPeloso2022}, we conclude that \(|f|^p\in W(C_0,L^1)\), as desired.
	\end{proof}
	
	We can now apply the characterization of weak convergence of configurations recalled in Section~\ref{sec:weak-limits} to immediately obtain the following stability result for sampling.
	
	\begin{prop}
		\label{prop:sampling-weak-limits}
		Let \(K\subseteq\overline{\Lambda_+}\) be compact, let \(0<p<\infty\), and let \(\Gamma\subseteq\cN\) be a separated sampling sequence for \(\PW{K}{p}\). Then every \(\Delta\in W(\Gamma)\) is sampling with the same bounds.
	\end{prop}
	
	Actually, the same argument gives the following more general statement: if \((\Delta_j)_j\subseteq\sS_\delta(\cN)\) is a sequence of sampling configurations for \(\PW{K}{p}\) with common sampling bounds and \(\Delta_j\xrightarrow{w}\Delta\), then \(\Delta\) is sampling with the same bounds.
	
	\section{Ergodic Measures on the Translation Hull}\label{sec:ergodic-measures}
	
	The group \(\cN\) is locally compact, second countable, unimodular, and amenable. We denote its Haar measure by \(|\cdot|\). Thus, for every non-empty compact set \(G\subseteq\cN\) and every \(\delta>0\), there exists a compact set \(F\subseteq\cN\) (of positive measure) such that \(|F\mathbin{\triangle}GF|<\delta|F|\). Such a set will be called \((G,\delta)\)-invariant. A sequence \((F_j)_{j\geq1}\) of compact subsets of \(\cN\) of positive measure is called a F{\o}lner sequence if, for every compact set \(G\subseteq\cN\) and every \(\delta>0\), the set \(F_j\) is \((G,\delta)\)-invariant for all sufficiently large \(j\). A F{\o}lner sequence \((F_j)_{j\geq1}\) is called tempered if there exists \(C>0\) such that
	\[
		\left|
		\bigcup_{k<j}F_k^{-1}F_j
		\right|
		\leq C|F_j|
		\qquad\text{for every }j\geq1.
	\]	
	It can be easily verified that the sequence \((\overline{B(0,j)})_{j\ge1}\) is a tempered F{\o}lner sequence.
	
	An invariant Borel probability measure \(\mu\) on \(W(\Gamma)\) is called ergodic if every Borel set \(A\subseteq W(\Gamma)\) such that \(\mu\bigl(T_u A\mathbin{\triangle}A\bigr)=0\) for every \(u\in\cN\) satisfies \(\mu(A)\in\{0,1\}\). We now recall an elementary fact of ergodic theory.
	
	\begin{lem}\label{lem:Extremal-ergodic}
		Let \(\mu\in\bbP_{\mathrm{inv}}(W(\Gamma))\). Then \(\mu\) is an extreme point of \(\bbP_{\mathrm{inv}}(W(\Gamma))\) if and only if \(\mu\) is ergodic.
	\end{lem}
	
	\begin{proof}
		Assume first that \(\mu\) is ergodic, and suppose that \(\mu=\theta\mu_1+(1-\theta)\mu_2\), with \(\mu_1,\mu_2\in\bbP_{\mathrm{inv}}(W(\Gamma))\) and \(0<\theta<1\). Since \(\mu_1\leq\theta^{-1}\mu\), one has \(\mu_1\ll\mu\). Let \(f:=\frac{d\mu_1}{d\mu}\). Then, for every \(h\in C(W(\Gamma))\) and every \(u\in\cN\),
		\[
			\int_{W(\Gamma)}
			h(f\circ T_u)\,d\mu
			=
			\int_{W(\Gamma)}
			(h\circ T_{u^{-1}})f\,d\mu
			=
			\int_{W(\Gamma)}
			h\,d\mu_1
			=
			\int_{W(\Gamma)}
			h\cdot f\,d\mu,
		\]
		where we used the invariance of \(\mu\) and \(\mu_1\). Since \(h\) is arbitrary, \(f\circ T_u=f\) \(\mu\)-almost everywhere for every \(u\in\cN\). Since \(\mu\) is ergodic, every invariant function in \(L^1(W(\Gamma),\mu)\) is almost surely constant. Hence \(f=c\) \(\mu\)-almost everywhere. As \(\mu_1\) is a probability measure, \(c=1\), thus \(\mu_1=\mu\). The same argument gives \(\mu_2=\mu\), proving that \(\mu\) is an extreme point of \(\bbP_{\mathrm{inv}}(W(\Gamma))\).
		
		Conversely, assume that \(\mu\) is extreme and let \(A\subseteq W(\Gamma)\) be a Borel set such that \(\mu(T_u^{-1}A\triangle A)=0\) for every \(u\in\cN\). If \(0<\mu(A)<1\), define \(\mu_A(E):=\frac{\mu(E\cap A)}{\mu(A)}\) and \(\mu_{A^c}(E):=\frac{\mu(E\cap A^c)}{\mu(A^c)}\). Since \(A\) is invariant modulo \(\mu\)-null sets, both \(\mu_A\) and \(\mu_{A^c}\) are invariant probability measures. Moreover, \(\mu=\mu(A)\mu_A+(1-\mu(A))\mu_{A^c}\). This is a nontrivial convex decomposition of \(\mu\) into invariant probability measures, contradicting extremality. Therefore \(\mu(A)\in\{0,1\}\), and \(\mu\) is ergodic.
	\end{proof}
	
	We refer to \cite{Lindenstrauss2001} for the next result.
	
	\begin{thm}\label{thm:pointwise-ergodic}
		Let \(\mu\) be an invariant ergodic Borel probability measure on \(W(\Gamma)\). Then, for every \(F\in L^1(W(\Gamma),\mu)\),
		\[
			\lim_{j\to\infty}\frac{1}{|B(0,j)|}
			\int_{B(0,j)}F(T_u\Sigma)\,du
			=
			\int_{W(\Gamma)}F(\Delta)\,d\mu(\Delta)
		\]
		for \(\mu\)-almost every \(\Sigma\in W(\Gamma)\).
	\end{thm}
	
	Notice that \(T_u\circ T_v=T_{vu}\). Thus, to apply
	the pointwise ergodic theorem for left actions, we
	consider the action \(u\mapsto T_{u^{-1}}\).
	Since \(\cN\) is unimodular and the balls \(B(0,j)\)
	are symmetric, the two averages coincide.

	\subsection{Ergodic Measures Realizing the Upper Density}
	The next lemma is an immediate consequence of Lemma~\ref{lem:weak-convergence-characterization}, the common separation bound for the configurations in \(W(\Gamma)\), and the polynomial volume growth of balls.
	
	\begin{lem}\label{lem:int-uniform-hull-count}
		Let \(\Gamma\subseteq\cN\) be uniformly separated. For every \(A>0\) and \(\eta>0\),
		\[
		\sup_{\Delta\in W(\Gamma)}
		\frac{\#\bigl(\Delta\cap B(0,R+A)\bigr)}{|B(0,R)|}
		\leq D^+(\Gamma)+\eta+o_R(1).
		\]
	\end{lem}
	
	We shall need an ergodic measure on the hull whose typical configurations realize the upper Beurling density of the original set. The following proposition provides such a measure.
	
	\begin{prop}\label{prop:int-inv-erg-measure}
		Let \(\Gamma\subseteq\cN\) be uniformly separated, and assume that \(D^+(\Gamma)>0\). Then there exists an invariant ergodic Borel probability measure \(\mu_{\mathrm{up}}\) on \(W(\Gamma)\) such that, for \(\mu_{\mathrm{up}}\)-almost every \(\Sigma\in W(\Gamma)\),
		\[
			\lim_{R\to\infty}\frac{\#(\Sigma\cap 	B(0,R))}{|B(0,R)|}=D^+(\Gamma).
		\]
	\end{prop}
	
	\begin{proof}
		By the definition of \(D^+(\Gamma)\), there exists a sequence
		of balls \(B(u_j,R_j)\), with \(R_j\to\infty\), such that
		\[
			\frac{\#(\Gamma\cap B(u_j,R_j))}{|B(0,R_j)|}
			\longrightarrow D^+(\Gamma).
		\] 
		Define
		\[
			\mu_{j,\Gamma}
			:=
			\frac{1}{|B(0,R_j)|}\int_{B(u_j,R_j)}\delta_{T_u\Gamma}\,du,
		\]
		which is a probability measure on \(W(\Gamma)\). After passing to a subsequence, we may assume that \(\mu_{j,\Gamma}\wkstar\mu_0\) for some Borel probability measure \(\mu_0\) on \(W(\Gamma)\). The measure \(\mu_0\) is invariant. Indeed, for \(u\in\cN\) and \(F\in C(W(\Gamma))\),
		\[
			\left|
			\int_{W(\Gamma)}F\circ T_u\,d\mu_{j,\Gamma}
			-
			\int_{W(\Gamma)}F\,d\mu_{j,\Gamma}
			\right|
			\leq
			\|F\|_\infty
			\frac{|(B(u_j,R_j)u)\mathbin{\triangle}B(u_j,R_j)|}{|B(0,R_j)|},
		\]
		and the right-hand side tends to zero. Passing to the limit gives \((T_u)_*\mu_0=\mu_0\).
		
		Fix \(\varphi\in C_c(\cN)\), with \(\varphi\ge0\) and \(\int_{\cN}\varphi=1\), and define \(N_\varphi(\Sigma):=\sum_{\sigma\in\Sigma}\varphi(\sigma)\) for any \(\Sigma\in W(\Gamma)\). Since \(\varphi\in C_c(\cN)\subset W(C_0,L^1)\), we obtain	
		\[
			N_\varphi(\Sigma_j)
			=
			\scal{\mu_{\Sigma_j}}{\varphi}
			\longrightarrow
			\scal{\mu_\Sigma}{\varphi}
			=
			N_\varphi(\Sigma)
		\]
		whenever \(\Sigma_j\xrightarrow{w}\Sigma\). Thus \(N_\varphi\) is continuous on \(W(\Gamma)\). Moreover, if \(\operatorname{supp}\varphi\subseteq B(0,A)\), using that the elements of \(W(\Gamma)\) have common uniform separation, we obtain
		\[
			|N_\varphi(\Delta)|
			\leq
			\|\varphi\|_\infty
			\sup_{\Delta\in W(\Gamma)}
			\#\bigl(\Delta\cap B(0,A)\bigr)
			<\infty,
		\]
		thus \(N_\varphi\) is bounded on \(W(\Gamma)\). Moreover,
		\[
			\int_{W(\Gamma)}N_\varphi(\Sigma)\,d\mu_{j,\Gamma}(\Sigma)
			=
			\frac{1}{|B(0,R_j)|}
			\sum_{\gamma\in\Gamma}
			\int_{B(u_j,R_j)}\varphi(u^{-1}\gamma)\,du.	
		\]
		If \(\gamma\notin B(u_j,R_j+A)\), then the corresponding integral vanishes, while it is \(1\) if \(\gamma\in B(u_j,R_j-A)\). Since the uniform separation of \(\Gamma\) gives \(\#\bigl(\Gamma\cap(B(u_j,R_j+A)\setminus B(u_j,R_j-A))\bigr)=o(|B(0,R_j)|)\), it follows that
		\[
			\int_{W(\Gamma)}N_\varphi\,d\mu_{j,\Gamma}
			=
			\frac{\#\bigl(\Gamma\cap B(u_j,R_j-A)\bigr)}{|B(0,R_j)|}
			+o(1)
			=
			\frac{\#(\Gamma\cap B(u_j,R_j))}{|B(0,R_j)|}
			+o(1)
			\longrightarrow D^+(\Gamma).
		\]
		This shows that
		\begin{equation}\label{eq:int-mu0}
			\int_{W(\Gamma)}N_\varphi\,d\mu_0
			=
			D^+(\Gamma).
		\end{equation}
		
		Define \(\operatorname{Int}(\nu):=\int_{W(\Gamma)}N_\varphi\,d\nu\) for every \(\nu\in\bbP_{\mathrm{inv}}(W(\Gamma))\)\footnote{Notice that \(\operatorname{Int}(\nu)\) is independent of the choice of the normalized test function \(\varphi\).}. We claim that \(\operatorname{Int}(\nu)\leq D^+(\Gamma)\). If \(\nu\in\bbP_{\mathrm{inv}}(W(\Gamma))\), invariance and Tonelli's theorem give 
		\[
			\operatorname{Int}(\nu)
			=
			\int_{W(\Gamma)}
			\frac{1}{|B(0,R)|}
			\int_{B(0,R)}
			N_\varphi(u^{-1}\Delta)\,du\,d\nu(\Delta).
		\]
		Since \(\operatorname{supp}\varphi\subseteq B(0,A)\) and \(\int_{\cN}\varphi=1\), one has
		\[
			\int_{B(0,R)}N_\varphi(u^{-1}\Delta)\,du
			\leq
			\#\bigl(\Delta\cap B(0,R+A)\bigr).
		\]
		Using Lemma~\ref{lem:int-uniform-hull-count}, then letting \(R\to\infty\) and \(\eta\rightarrow 0^+\), we obtain \(\operatorname{Int}(\nu)\leq D^+(\Gamma)\).
		
		Consider \(\sF:=\left\{\nu\in\bbP_{\mathrm{inv}}(W(\Gamma)):\operatorname{Int}(\nu)=D^+(\Gamma)\right\}\). The set \(\sF\) is nonempty because \(\mu_0\in\sF\). Moreover, \(\bbP_{\mathrm{inv}}(W(\Gamma))\) is weak-* compact and convex in \(C(W(\Gamma))^*\), while \(\operatorname{Int}\) is affine and weak-* continuous; hence \(\sF\) is weak-* compact and convex. By the Krein--Milman theorem, \(\sF\) has an extreme point; fix one and denote it by \(\mu_{\mathrm{up}}\). The set \(\sF\) is also a face of \(\bbP_{\mathrm{inv}}(W(\Gamma))\). Indeed, suppose that \(\nu=\theta\nu_1+(1-\theta)\nu_2\in\sF\), where \(0<\theta<1\) and \(\nu_1,\nu_2\in\bbP_{\mathrm{inv}}(W(\Gamma))\). Then \(D^+(\Gamma)=\theta\operatorname{Int}(\nu_1)+(1-\theta)\operatorname{Int}(\nu_2)\). Since both intensities are at most \(D^+(\Gamma)\), they must both equal \(D^+(\Gamma)\), and therefore \(\nu_1,\nu_2\in\sF\). This shows that \(\mu_{\mathrm{up}}\) is also extreme in \(\bbP_{\mathrm{inv}}(W(\Gamma))\), and hence, by Lemma~\ref{lem:Extremal-ergodic}, \(\mu_{\mathrm{up}}\) is ergodic. By construction, \(\operatorname{Int}(\mu_{\mathrm{up}})=D^+(\Gamma)\).
		
		Applying the pointwise ergodic theorem (Theorem~\ref{thm:pointwise-ergodic}) to the measure-preserving action \((T_u)_{u\in\cN}\), the ergodic measure \(\mu_{\mathrm{up}}\), the tempered F{\o}lner sequence of balls, and the bounded continuous function \(N_\varphi\), we obtain, for \(\mu_{\mathrm{up}}\)-almost every \(\Sigma\in W(\Gamma)\), 
		\[
			\lim_{R\to\infty}
			\frac{1}{|B(0,R)|}
			\int_{B(0,R)}N_\varphi(T_u\Sigma)\,du
			=
			\int_{W(\Gamma)}N_\varphi\,d\mu_{\mathrm{up}}
			=
			D^+(\Gamma).
		\]
		On the other hand,
		\[
			\int_{B(0,R)}N_\varphi(u^{-1}\Sigma)\,du
			=
			\#\bigl(\Sigma\cap B(0,R)\bigr)
			+
			o\bigl(|B(0,R)|\bigr).
		\]
		Indeed, the difference only involves the points of \(\Sigma\) in the corona \(B(0,R+A)\setminus B(0,R-A)\). This concludes the proof.
	\end{proof}
	
	Observe that the preceding construction does not necessarily yield \(\mu_{\mathrm{up}}=\mu_0\). Indeed, a priori, \(\mu_{\mathrm{up}}\) is only an extreme point of \(\sF\). However, ergodicity allows
	us to recover a similar property for \(\mu_{\mathrm{up}}\)-almost every \(\Sigma\in W(\Gamma)\).
	
	\begin{cor}\label{cor:int-mu-weak*-limit}
		Let \(\mu_{\mathrm{up}}\) be an invariant ergodic Borel probability measure as in Proposition~\ref{prop:int-inv-erg-measure}. Then, for \(\mu_{\mathrm{up}}\)-almost every \(\Sigma\in W(\Gamma)\), we have
		\[
			\frac{1}{|B(0,j)|}
			\int_{B(0,j)}
			\delta_{T_u\Sigma}\,du
			\wkstar
			\mu_{\mathrm{up}}
		\]
		as \(j\rightarrow\infty\).
	\end{cor}
	
	\begin{proof}
		Since \(W(\Gamma)\) is compact and metrizable, \(C(W(\Gamma))\) is separable in the uniform norm. Choose a countable uniformly dense family \((h_k)_{k\geq1}\subseteq C(W(\Gamma))\). Applying the pointwise ergodic theorem (Theorem~\ref{thm:pointwise-ergodic}) to every \(h_k\) and intersecting the corresponding conull sets, we obtain a single \(\mu_{\mathrm{up}}\)-conull set on which
		\[
			\frac{1}{|B(0,j)|}
			\int_{B(0,j)}
			h_k(T_u\Sigma)\,du
			\longrightarrow
			\int_{W(\Gamma)}h_k(\Delta)\,d\mu_{\mathrm{up}}(\Delta)
		\]
		for every \(k\geq1\). Uniform approximation then gives the same convergence for every \(h\in C(W(\Gamma))\).
	\end{proof}
	
	\subsection{Ergodic Measures Realizing the Lower Density}
	
	Proceeding as in the upper density case, we can prove the following results.
	\begin{prop}\label{prop:sam-inv-erg-measure}
		Let \(\Gamma\subseteq\cN\) be uniformly separated, and assume that \(D^-(\Gamma)>0\). Then there exists an invariant ergodic Borel probability measure \(\mu_{\mathrm{low}}\) on \(W(\Gamma)\) such that, for \(\mu_{\mathrm{low}}\)-almost every \(\Sigma\in W(\Gamma)\),
		\[
			\lim_{R\to\infty}
			\frac{\#(\Sigma\cap B(0,R))}{|B(0,R)|}
			=
			D^-(\Gamma).
		\]
	\end{prop}
	
	\begin{cor}\label{cor:sam-mu-weak*-limit}
		Let \(\mu_{\mathrm{low}}\) be an invariant ergodic Borel probability measure as in Proposition~\ref{prop:sam-inv-erg-measure}. Then, for \(\mu_{\mathrm{low}}\)-almost every \(\Sigma\in W(\Gamma)\), we have
		\[
			\frac{1}{|B(0,j)|}
			\int_{B(0,j)}
			\delta_{T_u\Sigma}\,du
			\wkstar
			\mu_{\mathrm{low}}
		\]
		as \(j\rightarrow\infty\).	
	\end{cor}
	
	\subsection{An Example}
		
		Let \(n=0\) and \(m=1\), and consider the canonical identification \(\cN\equiv\mathbb R\). Let \(\Gamma:=\bigl((-\infty,0)\cap2\bbZ\bigr)\cup\bigl([0,\infty)\cap\bbZ\bigr)\). Clearly, \(D^+(\Gamma)=1\) and \(D^-(\Gamma)=\frac12\). Moreover,	
		\[
			W(\Gamma)
			=
			\{\Gamma+t:t\in\mathbb R\}
			\sqcup
			W(\mathbb Z)
			\sqcup
			W(2\mathbb Z),
		\]
		where the three invariant components may be identified with \(\mathbb R\), \(\mathbb R/\mathbb Z\), and \(\mathbb R/2\mathbb Z\), respectively. Let \(O:=\{\Gamma+t:t\in\mathbb R\}\), and let \(\mu\) be an invariant Borel probability measure on \(W(\Gamma)\). If \(\mu(O)>0\), then the normalized restriction \(\mu(O)^{-1}\mu|_O\), transported to \(\mathbb R\) through the identification \(t\mapsto\Gamma+t\), would be a translation-invariant probability measure on \(\mathbb R\). No such measure exists; hence \(\mu(O)=0\). Since \(W(\mathbb Z)\) and \(W(2\mathbb Z)\) are closed, their union is closed and \(O\) is open in \(W(\Gamma)\). Therefore \(O\cap\operatorname{supp}\mu=\varnothing\), and consequently \(\operatorname{supp}\mu\subseteq W(\mathbb Z)\sqcup W(2\mathbb Z)\). We now describe all invariant Borel probability measures on \(W(\Gamma)\). Set \(\theta:=\mu(W(\bbZ))\), so that \(\mu(W(2\bbZ))=1-\theta\). Whenever \(\theta>0\), the normalized restriction \(\theta^{-1}\mu|_{W(\bbZ)}\) is an invariant probability measure on \(W(\bbZ)\). Identifying \(W(\bbZ)\) with \(\bbR/\bbZ\) through \(t+\bbZ\mapsto\bbZ+t\), it becomes a translation-invariant probability measure on \(\bbR/\bbZ\), and hence it coincides with the normalized Haar measure. Thus \(\theta^{-1}\mu|_{W(\bbZ)}=\int_0^1\delta_{\bbZ+t}\,dt\). Similarly, whenever \(\theta<1\), the normalized restriction \((1-\theta)^{-1}\mu|_{W(2\bbZ)}\) is the normalized Haar measure on \(W(2\bbZ)\simeq\bbR/2\bbZ\), and therefore \((1-\theta)^{-1}\mu|_{W(2\bbZ)}=\frac12\int_0^2\delta_{2\bbZ+t}\,dt\). Consequently, every invariant Borel probability measure on \(W(\Gamma)\) is of the form
		\[
			\mu
			=
			\theta\int_0^1\delta_{\bbZ+t}\,dt
			+
			\frac{1-\theta}{2}\int_0^2\delta_{2\bbZ+t}\,dt,
			\qquad
			0\leq\theta\leq1.
		\]
		If \(0<\theta<1\), then \(W(\bbZ)\) is an invariant Borel set with \(0<\mu(W(\bbZ))<1\), so \(\mu\) is not ergodic. Hence the only invariant ergodic Borel probability measures on \(W(\Gamma)\) are
		\[
			\mu_{\bbZ}
			:=
			\int_0^1\delta_{\bbZ+t}\,dt
			\qquad\text{and}\qquad
			\mu_{2\bbZ}
			:=
			\frac12\int_0^2\delta_{2\bbZ+t}\,dt.
		\]
		Their supports are \(W(\bbZ)\) and \(W(2\bbZ)\), respectively.
		
		Finally, set \(\mu_j:=\frac{1}{2j}\int_{-j}^j\delta_{\Gamma-u}\,du\), and choose a nonnegative function \(\varphi\in C_c(\bbR)\)
		such that \(\int_{\bbR}\varphi(x)\,dx=1\). Define \(f(\Delta):=\sum_{\delta\in\Delta}\varphi(\delta)\) for \(\Delta\in W(\Gamma)\). By local matching, \(f\in C(W(\Gamma))\). Moreover, proceeding as in the proof of \eqref{eq:int-mu0}, we can see that
		\[
			\int_{W(\Gamma)}f\,d\mu_j
			=
			\frac{\#(\Gamma\cap(-j,j))}{2j}
			+O(j^{-1})
			\longrightarrow\frac34.
		\]
		On the other hand,
		\[
			\int_{W(\Gamma)}f\,d\mu_{\mathrm{up}}
			=
			\int_0^1\sum_{k\in\bbZ}\varphi(k+t)\,dt
			=
			\sum_{k\in\bbZ}\int_k^{k+1}\varphi(x)\,dx
			=
			\int_{\bbR}\varphi(x)\,dx=1.
		\]
		Consequently, \(\mu_j\) does not converge weak-*
		to \(\mu_{\mathrm{up}}\). This shows that the conclusions of both
		Corollaries~\ref{cor:int-mu-weak*-limit} and~\ref{cor:sam-mu-weak*-limit} need not hold for \(\Gamma\) itself.
		
	\section{Hilbertian Rigidity at Critical Density}\label{sec:Hilbert-critical-density}
	
	In this section, we establish two complementary rigidity results
	at critical density in the Hilbertian setting. At critical upper
	density, interpolation on enlarged spectral sets forces the
	uniqueness property at spectrum \(K\) for \(\mu_{\mathrm{up}}\)-almost
	every configuration, whereas, at critical lower density, sampling
	on smaller spectral sets forces the restriction operator at spectrum
	\(K\) to have dense range for \(\mu_{\mathrm{low}}\)-almost every
	configuration.
	
	Let us first briefly recall the weak localization and homogeneous approximation properties for reproducing kernel Hilbert spaces; see \cite[Section~2.1]{Romeroetal} for further details. Fix a compact set \(K'\subseteq\Lambda_+\), and let \(k_{(\zeta,x)}^{K'}\) denote the reproducing kernel of \(\PW{K'}{2}(\cN)\) at \((\zeta,x)\in\cN\). Weak localization means that, for every \(\eta>0\), there exists \(r=r(\eta)>0\) such that
	\begin{equation}\label{eq:axiom-WL}
		\sup_{(\zeta,x)\in\cN}
		\int_{\cN\setminus B((\zeta,x),r)}
		\bigl|k_{(\zeta,x)}^{K'}(\zeta',x')\bigr|^2
		\,d\zeta'\,dx'
		<\eta^2.
	\end{equation}
	The homogeneous approximation property means that, whenever \(\Gamma\subseteq\cN\) and \((k_\gamma^{K'})_{\gamma\in\Gamma}\) is a Bessel sequence, for every \(\eta>0\) there exists \(r=r(\eta)>0\) such that
	\begin{equation}\label{eq:axiom-HAP}
		\sup_{(\zeta,x)\in\cN}
		\sum_{\gamma\in\Gamma\setminus B((\zeta,x),r)}
		\bigl|k_{(\zeta,x)}^{K'}(\gamma)\bigr|^2
		<\eta^2.
	\end{equation}
	The validity of both properties in our setting is explained in the proof of \cite[Proposition~5.18]{CalziPelosoCarlesonSampling}.
	
	\subsection{Critical Interpolation and Uniqueness}
	
	We first consider the interpolation problem. Using concentration operators and the localization of the reproducing kernels, we estimate the trace of the concentration operator compressed to the orthogonal complement of the closed linear span of the reproducing kernels indexed by a typical configuration. At critical density, the resulting asymptotic upper bound tends to zero as the spectral enlargement shrinks, implying that almost every configuration selected by \(\mu_{\mathrm{up}}\) is a uniqueness set for \(\PW{K}{2}\).
	
	\begin{lem}\label{lem:int-trace-estimate}
		Let \(K'\subseteq\Lambda_+\) be a compact set of positive Lebesgue measure. Assume that \(\Sigma\) is interpolating for
		\(\PW{K'}{2}\) and that
		\[
			\lim_{R\to\infty}
			\frac{\#\bigl(\Sigma\cap B(0,R)\bigr)}{|B(0,R)|}
			=
			D,
		\]
		where \(D\in[0,\infty)\). Let \(P_\Sigma^{K'}\) be the orthogonal projection onto
		\(\overline{\operatorname{span}}\{k_\sigma^{K'}:
		\sigma\in\Sigma\}\), set
		\(Q_\Sigma^{K'}:=I-P_\Sigma^{K'}\), and define \(A_R^{K'}:=P_{K'}M_{\chi_{B(0,R)}}P_{K'}\big|_{\PW{K'}{2}}\). Then
		\[
			\int_{B(0,R)}\|Q_\Sigma^{K'} 	k_u^{K'}\|_{L^2(\cN)}^2\,du
			=
			\tr\bigl(
			Q_\Sigma^{K'} A_R^{K'} Q_\Sigma^{K'}
			\bigr)
			\leq
			\left(
			d_{K'}
			-D
			\right)|B(0,R)|
			+o\bigl(|B(0,R)|\bigr)
		\]
		as \(R\to\infty\).
	\end{lem}
	
	\begin{proof}
		The first equality is just a simple computation. Let us move to the trace estimate. The orthogonal projection \(P_{K'}\) is the right convolution operator against \(k_0^{K'}\). Moreover, \(\tr(A_R^{K'})=d_{K'}|B(0,R)|\).
		
		Since \(\Sigma\) is interpolating for \(\PW{K'}{2}\), the normalized reproducing kernels \(\widetilde{k}_\sigma^{K'}\) form a Riesz sequence. Let \(c>0\) be a lower Riesz bound. By \eqref{eq:axiom-WL}, we may choose
		\(s_R\to\infty\), with \(s_R=o(R)\), such that
		\begin{equation}\label{eq:normalized-WL}
			\sup_{u\in\cN}
			\int_{\cN\setminus B(u,s_R)}
			|\widetilde{k}_u^{K'}(r)|^2\,dr
			=
			o_R(1).
		\end{equation}
		Let \(P_R\) be the orthogonal projection onto \(\operatorname{span}\bigl\{\widetilde{k}_\sigma^{K'}: \sigma\in\Sigma\cap B(0,R-s_R)\bigr\}\). Since these vectors form a Riesz sequence, \(\tr(P_R)=\#\bigl(\Sigma\cap B(0,R-s_R)\bigr)\). As \(R-s_R\to\infty\) and \(\frac{|B(0,R-s_R)|}{|B(0,R)|}=\left(1-\frac{s_R}{R}\right)^{(n+m)/\theta}\rightarrow1\), the assumed counting asymptotics give
		\begin{equation}\label{eq:trace-PR}
			\tr(P_R)
			=
			D|B(0,R)|
			+
			o\bigl(|B(0,R)|\bigr).
		\end{equation}
		
		The lower Riesz bound implies the operator inequality \(c P_R\leq\sum_{\sigma\in\Sigma\cap B(0,R-s_R)}\widetilde{k}_\sigma^{K'}\otimes\widetilde{k}_\sigma^{K'}\). If \(\sigma\in B(0,R-s_R)\) and \(r\notin B(0,R)\), then
		\(d(\sigma,r)\geq s_R\), and therefore
		\(\cN\setminus B(0,R)\subseteq\cN\setminus B(\sigma,s_R)\).
		Hence, by \eqref{eq:normalized-WL},
		\[
			\left\langle
			(I-A_R^{K'})\widetilde{k}_\sigma^{K'},
			\widetilde{k}_\sigma^{K'}
			\right\rangle
			=
			\int_{\cN\setminus B(0,R)}
			|\widetilde{k}_\sigma^{K'}(r)|^2\,dr
			\leq
			\int_{\cN\setminus B(\sigma,s_R)}
			|\widetilde{k}_\sigma^{K'}(r)|^2\,dr
			=
			o_R(1),
		\]
		uniformly for \(\sigma\in\Sigma\cap B(0,R-s_R)\). Conjugating the preceding operator inequality by
		\((I-A_R^{K'})^{1/2}\), taking traces, and using the previous estimate, we obtain
		\[
			c
			\tr\bigl(
			P_R(I-A_R^{K'})P_R
			\bigr)
			\leq
			o_R(1)\,
			\#\bigl(\Sigma\cap B(0,R-s_R)\bigr).
		\]
		By \eqref{eq:trace-PR}, \(\tr\bigl(P_R(I-A_R^{K'})P_R\bigr)=o\bigl(|B(0,R)|\bigr)\). It follows that \(\tr(P_RA_R^{K'}P_R)=D|B(0,R)|+o\bigl(|B(0,R)|\bigr)\). Since \(\operatorname{ran}P_R\subseteq\operatorname{ran}P_\Sigma^{K'}\), one has
		\(P_R\leq P_\Sigma^{K'}\). The positivity of \(A_R^{K'}\) therefore yields
		\begin{equation}\label{eq:trace-PGamma-AR}
			\tr\bigl(
			P_\Sigma^{K'} A_R^{K'} P_\Sigma^{K'}
			\bigr)
			\geq
			D|B(0,R)|
			+
			o\bigl(|B(0,R)|\bigr).
		\end{equation}
		Finally, since \(P_\Sigma^{K'}+Q_\Sigma^{K'}=I\) and \(P_\Sigma^{K'}Q_\Sigma^{K'}=0\), the cyclicity of the trace and \eqref{eq:trace-PGamma-AR} yield
		\[
			\tr\bigl(
			Q_\Sigma^{K'} A_R^{K'} Q_\Sigma^{K'}
			\bigr)
			=
			\tr(A_R^{K'})
			-
			\tr\bigl(
			P_\Sigma^{K'} A_R^{K'} P_\Sigma^{K'}
			\bigr)
			\leq
			\left(d_{K'}
			-
			D
			\right)|B(0,R)|
			+
			o\bigl(|B(0,R)|\bigr),
		\]
		which proves the assertion. \qedhere
	\end{proof}
	
	\begin{prop}\label{prop:int-L2-uniqueness}
		Let \(K\subseteq\Lambda_+\) be a compact set of positive Lebesgue measure, and let \(\Gamma\subseteq\cN\) be uniformly separated. Assume that \(D^+(\Gamma)=d_K\) and that, for every sufficiently small \(\varepsilon>0\), every \(\Sigma\in W(\Gamma)\) is interpolating for \(\PW{K_\varepsilon}{2}\). Let \(\mu_{\mathrm{up}}\) be an invariant ergodic Borel probability measure on \(W(\Gamma)\) as provided by Proposition~\ref{prop:int-inv-erg-measure}. Then, for \(\mu_{\mathrm{up}}\)-almost every \(\Sigma\in W(\Gamma)\), \(\Sigma\) is a uniqueness set for \(\PW{K}{2}\).
	\end{prop}
	
	\begin{proof}
		If \(u\in\cN\) and \(\Sigma\in W(\Gamma)\), we define
		\(F_{\varepsilon,u}(\Sigma):=\|Q_\Sigma^{K_\varepsilon} k_u^{K_\varepsilon}\|_{L^2(\cN)}^2\). The function \(F_{\varepsilon,u}\) is upper semicontinuous\footnote{Using the interpolation transfer given by Proposition~\ref{prop:interpolation-transfer}, it is actually possible to prove that \(F_{\varepsilon,u}\) is continuous when \(\varepsilon>0\), but we are not going to need this fact.} and bounded on \(W(\Gamma)\) for every \(\varepsilon\geq0\). Moreover, covariance under left translations gives
		\(F_{\varepsilon,u}(\Sigma)=F_{\varepsilon,0}(u^{-1}\Sigma)\).
		Since \(\mu_{\mathrm{up}}\) is invariant, the quantity \(\int_{W(\Gamma)}F_{\varepsilon,u}(\Sigma)\,d\mu_{\mathrm{up}}(\Sigma)\) is well defined and independent of \(u\in\cN\). Therefore, for every \(R>0\), Fubini's theorem gives
		\[
			\int_{W(\Gamma)}F_{\varepsilon,u}(\Sigma)\,d\mu_{\mathrm{up}}(\Sigma)
			=
			\int_{W(\Gamma)}
			\frac{1}{|B(0,R)|}
			\int_{B(0,R)}
			F_{\varepsilon,q_0}(\Sigma)\,dq_0\,d\mu_{\mathrm{up}}(\Sigma).
		\]
		By Proposition~\ref{prop:int-inv-erg-measure}, for \(\mu_{\mathrm{up}}\)-almost every \(\Sigma\in W(\Gamma)\), \(D^+(\Sigma)=d_K=D^+(\Gamma)\). Since every such \(\Sigma\) is interpolating for \(\PW{K_\varepsilon}{2}(\cN)\) and \(0\leq F_{\varepsilon,u}(\Sigma)\leq\|k_u^{K_\varepsilon}\|_{L^2(\cN)}^2=d_{K_\varepsilon}\), the reverse Fatou lemma, Lemma~\ref{lem:int-trace-estimate} applied with \(K'=K_\varepsilon\), and \(F_{0,u}(\Sigma)\leq F_{\varepsilon,u}(\Sigma)\) yield
		\[
			0
			\leq
			\int_{W(\Gamma)}
			F_{0,u}(\Sigma)\,d\mu_{\mathrm{up}}(\Sigma)
			\leq
			\int_{W(\Gamma)}
			F_{\varepsilon,u}(\Sigma)\,d\mu_{\mathrm{up}}(\Sigma)
			\leq
			d_{K_\varepsilon}-d_K.
			\]
			Letting \(\varepsilon\rightarrow 0^+\), we obtain
			\[
			\int_{W(\Gamma)}F_{0,u}(\Sigma)\,d\mu_{\mathrm{up}}(\Sigma)
			=
			0.
		\]
		Since \(F_{0,u}\geq0\), it follows that \(F_{0,u}=0\) \(\mu_{\mathrm{up}}\)-almost everywhere. Specifically, define \(\Omega_u\subseteq W(\Gamma)\) as the \(\mu_{\mathrm{up}}\)-conull set on which \(F_{0,u}=0\). Now let \(\cD\subseteq\cN\) be a countable dense subset, and let \(\Omega:=\cap_{u\in\cD}\Omega_u\). If \(\Sigma\in\Omega\) and \(f\in\PW{K}{2}\) vanishes on \(\Sigma\), then \(F_{0,u}(\Sigma)=0\) for every \(u\in\cD\), and hence \(f(u)=0\) for every \(u\in\cD\). Since \(f\) is continuous and \(\cD\) is dense in \(\cN\), it follows that \(f\equiv0\). Thus every \(\Sigma\in\Omega\) is a uniqueness set for \(\PW{K}{2}\).
	\end{proof}
	
	\subsection{Critical Sampling and Completeness}
	
	We next consider the sampling problem. We estimate the trace of the spatial cutoff compressed to the orthogonal complement of the range of the restriction operator. Combining this estimate with the ergodic theorem and an exhaustion by compactly supported cutoffs, we show that the adjoint restriction operator has trivial kernel almost everywhere at critical density. Thus, for almost every configuration selected by \(\mu_{\mathrm{low}}\), the restriction operator has dense range.
	
	\begin{lem}\label{lem:sam-trace-estimate}
		Let \(K'\subseteq \Lambda_+\) be compact, and assume that \(\Sigma\subseteq\cN\) is sampling for \(\PW{K'}{2}\) and that
		\[
			\lim_{R\to\infty}
			\frac{\#\bigl(\Sigma\cap B(0,R)\bigr)}{|B(0,R)|}
			=
			d
		\]
		for some \(d\geq0\). Let \(P_{\Sigma,K'}\) be the orthogonal projection of \(\ell^2(\Sigma)\) onto \(\operatorname{ran}R_{\Sigma,K',2}\), set \(Q_{\Sigma,K'}:=I-P_{\Sigma,K'}\), and let \(D_{\Sigma,R}\) be the orthogonal projection of \(\ell^2(\Sigma)\) onto \(\ell^2\bigl(\Sigma\cap B(0,R)\bigr)\). Then
		\[
			\tr\bigl(Q_{\Sigma,K'} 		D_{\Sigma,R}Q_{\Sigma,K'}\bigr)
			\leq
			\left(
			d-d_{K'}
			\right)|B(0,R)|
			+o\bigl(|B(0,R)|\bigr)
		\]
		as \(R\to\infty\).
	\end{lem}
	
	\begin{proof}
		Since \(\tr(D_{\Sigma,R})=\#\bigl(\Sigma\cap B(0,R)\bigr)=d|B(0,R)|+o\bigl(|B(0,R)|\bigr)\), it is enough to prove that
		\[
			\tr\bigl(P_{\Sigma,K'} 		D_{\Sigma,R}P_{\Sigma,K'}\bigr)
			\geq d_{K'}|B(0,R)|+o\bigl(|B(0,R)|\bigr).
		\]
		
		Define \(A_R:=P_{K'}M_{\chi_{B(0,R)}}P_{K'}|_{\PW{K'}{2}}\). Then we have \(\tr(A_R)=d_{K'}|B(0,R)|\) and \(\tr(A_R-A_R^2)
		=o\bigl(|B(0,R)|\bigr)\) (cf. \cite{Landau1967}). Fix \(\delta>0\). Since \(\Sigma\) is sampling for \(\PW{K'}{2}\), the family \((k_\sigma^{K'})_{\sigma\in\Sigma}\) is a Bessel sequence. The homogeneous approximation property \eqref{eq:axiom-HAP} therefore provides \(r=r(\delta)>0\) such that
		\[
			\sup_{(\zeta,x)\in\cN}
			\sum_{\sigma\in\Sigma\setminus B((\zeta,x),r)}
			|k_{(\zeta,x)}^{K'}(\sigma)|^2
			<\delta^2.
		\]
		
		For \(R>r\), let \(E_{R-r}\) be the spectral subspace of \(A_{R-r}\) corresponding to \(\left[\frac12,1\right]\), and set \(N_R:=\dim E_{R-r}\). If \((\lambda_h(R-r))_h\) are the eigenvalues of \(A_{R-r}\), then
		\[
			\sum_{\lambda_h(R-r)<\frac12}
			\lambda_h(R-r)
			\leq
			2\tr\bigl(A_{R-r}-A_{R-r}^2\bigr).
		\]
		Since every eigenvalue of \(A_{R-r}\) is at most \(1\), it follows that \(N_R \geq d_{K'}|B(0,R-r)|-o(|B(0,R)|)\).
		
		Since \(R_{\Sigma,K',2}\) is bounded below, it is injective, and hence \(\dim R_{\Sigma,K',2}(E_{R-r})=N_R\). Let \((v_\alpha)_{\alpha=1}^{N_R}\) be an orthonormal basis of \(R_{\Sigma,K',2}(E_{R-r})\). Since \(R_{\Sigma,K',2}(E_{R-r})\subseteq\operatorname{ran}P_{\Sigma,K'}\),
		\[
			\tr\bigl(P_{\Sigma,K'} 		D_{\Sigma,R}P_{\Sigma,K'}\bigr)
			\geq
			\sum_{\alpha=1}^{N_R}
			\langle D_{\Sigma,R}v_\alpha,v_\alpha\rangle
			=
			N_R-\sum_{\alpha=1}^{N_R}
			\bigl\|(I-D_{\Sigma,R})v_\alpha\bigr\|_{\ell^2(\Sigma)}^2.
		\]
		
		For every \(\alpha\), let \(g_\alpha\in E_{R-r}\) be the unique function such that \(R_{\Sigma,K',2} g_\alpha=v_\alpha\), and define \(h_\alpha:=(A_{R-r}|_{E_{R-r}})^{-1}g_\alpha\). Then \(g_\alpha=A_{R-r}h_\alpha\) and \(\left\|\bigl(A_{R-r}|_{E_{R-r}}\bigr)^{-1}\right\|\leq2\). If \(A>0\) is a lower sampling constant for \(\Sigma\), then \((g_\alpha)_{\alpha=1}^{N_R}\) is a Bessel family in \(\PW{K'}{2}\) with bound \(A^{-2}\), and hence \((h_\alpha)_{\alpha=1}^{N_R}\) is Bessel with bound \(\frac{4}{A^2}\). This and the reproducing formula for \(g_\alpha\) yield
		\[
		\begin{aligned}
			\sum_{\alpha=1}^{N_R}
			\bigl\|(I-D_{\Sigma,R})v_\alpha\bigr\|_{\ell^2(\Sigma)}^2
			&=
			\sum_{\sigma\in\Sigma\setminus B(0,R)}
			\sum_{\alpha=1}^{N_R}
			\left|
			\left\langle
			h_\alpha,
			P_{K'}\bigl(\chi_{B(0,R-r)}k_\sigma^{K'}\bigr)
			\right\rangle
			\right|^2\\
			&\leq
			\frac{4}{A^2}
			\sum_{\sigma\in\Sigma\setminus B(0,R)}
			\left\|
			P_{K'}\bigl(\chi_{B(0,R-r)}k_\sigma^{K'}\bigr)
			\right\|_{L^2(\cN)}^2\\
			&\leq
			\frac{4}{A^2}
			\int_{B(0,R-r)}
			\sum_{\sigma\in\Sigma\setminus B(0,R)}
			|k_{(\zeta,x)}^{K'}(\sigma)|^2
			\,d\zeta\,dx.
		\end{aligned}
		\]
		If \((\zeta,x)\in B(0,R-r)\) and \(\sigma\notin B(0,R)\), then \(d((\zeta,x),\sigma)\geq r\). The homogeneous approximation property \eqref{eq:axiom-HAP} thus yields
		\[
			\sum_{\alpha=1}^{N_R}
			\bigl\|(I-D_{\Sigma,R})v_\alpha\bigr\|_{\ell^2(\Sigma)}^2
			\leq
			\frac{4\delta^2}{A^2}|B(0,R-r)|.
		\]
		
		Combining the preceding estimates, we obtain
		\[
			\tr\bigl(P_{\Sigma,K'} 		D_{\Sigma,R}P_{\Sigma,K'}\bigr)
			\geq
			\left(d_{K'}-\frac{4\delta^2}{A^2}\right)|B(0,R-r)|-2\tr\bigl(A_{R-r}-A_{R-r}^2\bigr).	
		\]
		We now divide by \(|B(0,R)|\), let \(R\to\infty\), and then let \(\delta\rightarrow 0^+\).
	\end{proof}
	
	Fix \((\chi_j)_{j\ge1} \subset C_c(\cN)\) such that \(0\le\chi_j\le1\), \(\chi_j\le\chi_{j+1}\) for every \(j\ge1\), and \(\chi_j\rightarrow1\). For any \(j\ge1\) and \(\Delta \in W(\Gamma)\), define\footnote{The definition of \(\beta_j\) and the lemma below extend to any \(p\in(1,\infty)\) upon replacing \(2\) by the conjugate exponent \(p'\) and considering the restriction operator on \(\PW{K}{p}\).}
	\[
		\beta_j(\Delta)
		:=
		\sup\left\{\left(\sum_{\delta\in\Delta}\chi_j(\delta)|c_\delta|^2\right)^{1/2} : c \in\ell^{2}(\Delta), \|c\|_{\ell^{2}(\Delta)}\le1, R_{\Delta,K,2}^*c=0 \right\}.
	\]
	Observe that \(0\le\beta_j\le1\). We now just need to show that \(\beta_j\) is measurable for every \(j\ge1\).
	
	\begin{lem}\label{lem:beta-j-USC}
		The function \(\beta_j : W(\Gamma) \rightarrow \bbR\) is upper semicontinuous for any \(j\ge1\).
	\end{lem}
	
	\begin{proof}
		Suppose \(\Delta_k\xrightarrow{w}\Delta\), and set \(L:=\limsup_k\beta_j(\Delta_k)\). Passing to a subsequence (still denoted by \(k\)), we can assume that \(\beta_j(\Delta_k)\longrightarrow L\). Then, for every \(k\geq1\), there exists \(c^{(k)}\in\ker R_{\Delta_k,K,2}^*\) such that \(\|c^{(k)}\|_{\ell^2(\Delta_k)}\leq1\) and
		\begin{equation}\label{eq:c-k-almost-extremizer}
			\left(
			\sum_{\delta\in\Delta_k}
			\chi_j(\delta)|c_\delta^{(k)}|^2
			\right)^{1/2}
			\geq
			\beta_j(\Delta_k)-\frac1k.
		\end{equation}
		
		Let us enumerate \(\Delta\) as \(\Delta=\{\delta_s:s\in J\}\), where \(J\subseteq\bbN\) is possibly finite or empty. By Lemma~\ref{lem:local-matching}, for every \(s\in J\) and every sufficiently large \(k\), we may choose \(\delta_{s,k}\in\Delta_k\) such that \(\delta_{s,k}\to\delta_s\). Since
		\[
		\left|c_{\delta_{s,k}}^{(k)}\right|
		\leq
		\|c^{(k)}\|_{\ell^2(\Delta_k)}
		\leq1,
		\]
		the sequence \(\bigl(c_{\delta_{s,k}}^{(k)}\bigr)_k\) is bounded for every \(s\in J\). A standard diagonal argument therefore yields a subsequence, still indexed by \(k\), and numbers \(c_{\delta_s}\in\bbC\) such that \(c_{\delta_{s,k}}^{(k)}\longrightarrow c_{\delta_s}\) for every \(s\in J\). We then define \(c:=\bigl(c_{\delta_s}\bigr)_{s\in J}\).
		
		Fix a finite subset \(J_0\subseteq J\). Since the points \(\delta_s\), \(s\in J_0\), are distinct, the corresponding points \(\delta_{s,k}\), \(s\in J_0\), are distinct for all sufficiently large \(k\). Hence
		\[
		\sum_{s\in J_0}|c_{\delta_s}|^2
		=
		\lim_{k\to\infty}
		\sum_{s\in J_0}|c_{\delta_{s,k}}^{(k)}|^2
		\leq
		\limsup_{k\to\infty}
		\|c^{(k)}\|_{\ell^2(\Delta_k)}^2
		\leq1.
		\]
		Since \(J_0\) is arbitrary, it follows that \(c\in\ell^2(\Delta)\) with \(\|c\|_{\ell^2(\Delta)}\leq1\).
		
		We now prove that \(R_{\Delta,K,2}^*c=0\). Fix \(f\in\PW{K}{2}\). Since the counting measures associated with the elements of \(W(\Gamma)\) are \(2\)-Carleson measures with a common Carleson constant (see \cite[Corollary~4.9]{CalziPelosoCarlesonSampling}), the sequences \(R_{\Delta_k,K,2}f\) and \(R_{\Delta,K,2}f\) belong to \(\ell^2(\Delta_k)\) and \(\ell^2(\Delta)\), respectively. Hence all the pairings below are well defined. Moreover, since \(R_{\Delta_k,K,2}^*c^{(k)}=0\),
		\[
		\sum_{\delta\in\Delta_k}
		f(\delta)\overline{c_\delta^{(k)}}=0
		\]
		for every \(k\).
		
		Set
		\[
		G_f(u):=\sup_{v\in B(u,1)}|f(v)|^2.
		\]
		By Lemma~\ref{lem:PW-Amalgam}, \(G_f\in L^1(\cN)\). Let \(\rho\in(0,1)\) be smaller than one half of a common separation constant for the elements of \(W(\Gamma)\). The balls \(B(\sigma,\rho)\), \(\sigma\in\Sigma\), are then pairwise disjoint for every \(\Sigma\in W(\Gamma)\). Moreover, if \(u\in B(\sigma,\rho)\), then \(\sigma\in B(u,1)\), and hence \(G_f(u)\geq|f(\sigma)|^2\). Therefore, for every \(R>\rho\),
		\[
		\sup_{\Sigma\in W(\Gamma)}
		\sum_{\sigma\in\Sigma\setminus B(0,R)}
		|f(\sigma)|^2
		\leq
		\frac{1}{|B(0,\rho)|}
		\int_{\cN\setminus B(0,R-\rho)}
		G_f(u)\,du,
		\]
		and the right-hand side tends to zero as \(R\to\infty\).
		
		Choose \(R>0\) such that \(\Delta\cap\partial B(0,R)=\varnothing\). By Lemma~\ref{lem:local-matching}, for all sufficiently large \(k\), the points of \(\Delta_k\cap B(0,R)\) correspond exactly to the points of \(\Delta\cap B(0,R)\). Since the latter set is finite, the convergence of the corresponding points and coefficients gives
		\[
		\sum_{\delta\in\Delta_k\cap B(0,R)}
		f(\delta)\overline{c_\delta^{(k)}}
		\longrightarrow
		\sum_{\delta\in\Delta\cap B(0,R)}
		f(\delta)\overline{c_\delta}.
		\]
		On the other hand, by the Cauchy--Schwarz inequality,
		\[
		\left|
		\sum_{\delta\in\Delta_k\setminus B(0,R)}
		f(\delta)\overline{c_\delta^{(k)}}
		\right|
		\leq
		\left(
		\sum_{\delta\in\Delta_k\setminus B(0,R)}
		|f(\delta)|^2
		\right)^{1/2},
		\]
		because \(\|c^{(k)}\|_{\ell^2(\Delta_k)}\leq1\). Similarly,
		\[
		\left|
		\sum_{\delta\in\Delta\setminus B(0,R)}
		f(\delta)\overline{c_\delta}
		\right|
		\leq
		\left(
		\sum_{\delta\in\Delta\setminus B(0,R)}
		|f(\delta)|^2
		\right)^{1/2}.
		\]
		The uniform tail estimate shows that both terms tend to zero as \(R\to\infty\), uniformly in \(k\) for the first one. We thus obtain
		\[
		\sum_{\delta\in\Delta}
		f(\delta)\overline{c_\delta}
		=
		\lim_{k\to\infty}
		\sum_{\delta\in\Delta_k}
		f(\delta)\overline{c_\delta^{(k)}}
		=0.
		\]
		Since \(f\in\PW{K}{2}\) was arbitrary, it follows that \(R_{\Delta,K,2}^*c=0\).
		
		Finally, since \(\chi_j\in C_c(\cN)\), by Lemma~\ref{lem:local-matching} and convergence of the corresponding coefficients, we have
		\[
		\sum_{\delta\in\Delta_k}
		\chi_j(\delta)|c_\delta^{(k)}|^2
		\longrightarrow
		\sum_{\delta\in\Delta}
		\chi_j(\delta)|c_\delta|^2.
		\]
		Since \(c\in\ell^2(\Delta)\), \(\|c\|_{\ell^2(\Delta)}\leq1\), and \(R_{\Delta,K,2}^*c=0\), passing to the limit in \eqref{eq:c-k-almost-extremizer} gives
		\[
		\beta_j(\Delta)
		\geq
		\left(
		\sum_{\delta\in\Delta}
		\chi_j(\delta)|c_\delta|^2
		\right)^{1/2}
		\geq L,
		\]
		as desired.
	\end{proof}
	
	\begin{prop}\label{prop:sam-Hilbert-completeness}
		Let \(K\subseteq\Lambda_+\) be compact convex with non-empty interior, and let \(\Gamma\subseteq\cN\) be uniformly separated. Assume that \(D^-(\Gamma)=d_K\) and that, for every compact set \(K'\Subset\operatorname{int}K\), every \(\Sigma\in W(\Gamma)\) is sampling for \(\PW{K'}{2}\). Let \(\mu_{\mathrm{low}}\) be an invariant ergodic Borel probability measure on
		\(W(\Gamma)\) as provided by
		Proposition~\ref{prop:sam-inv-erg-measure}. Then, for \(\mu_{\mathrm{low}}\)-almost every \(\Sigma\in W(\Gamma)\), \(\overline{R_{\Sigma,K,2}\bigl(\PW{K}{2}\bigr)}
		=\ell^2(\Sigma)\). Equivalently, \(\ker R_{\Sigma,K,2}^*=\{0\}\).
	\end{prop}
	
	\begin{proof}
		Choose an increasing sequence of compact convex sets
		\(K_\ell\Subset\operatorname{int}K\) such that
		\(d_{K_\ell}\to d_K\). By assumption, every
		\(\Delta\in W(\Gamma)\) is sampling for \(\PW{K_\ell}{2}\). For \(\Delta\in W(\Gamma)\), let \(Q_{\Delta,K_\ell}\) be the
		orthogonal projection of \(\ell^2(\Delta)\) onto
		\(\ker R_{\Delta,K_\ell,2}^*\). Since
		\(\ker R_{\Delta,K,2}^*\subseteq\ker R_{\Delta,K_\ell,2}^*\), one has
		\begin{equation}\label{eq:beta-projection-bound}
			\beta_j(\Delta)^2
			\leq
			\sum_{\delta\in\Delta}
			\chi_j(\delta)
			\langle Q_{\Delta,K_\ell}e_\delta,e_\delta\rangle.
		\end{equation}
		
		Fix \(j,\ell\geq1\). By Theorem~\ref{thm:pointwise-ergodic} and Proposition~\ref{prop:sam-inv-erg-measure}, we may
		choose \(\Sigma\in W(\Gamma)\) such that
		\begin{equation}\label{eq:beta-ergodic-average}
			\int_{W(\Gamma)}
			\beta_j(\Delta)^2\,d\mu_{\mathrm{low}}(\Delta)
			=
			\lim_{R\to\infty}
			\frac1{|B(0,R)|}
			\int_{B(0,R)}
			\beta_j(T_u\Sigma)^2\,du
		\end{equation}
		and
		\[
			\lim_{R\to\infty}
			\frac{\#(\Sigma\cap B(0,R))}{|B(0,R)|}
			=
			d_K.
		\]
		By covariance and \eqref{eq:beta-projection-bound},
		\[
			\beta_j(T_u\Sigma)^2
			\leq
			\sum_{\sigma\in\Sigma}
			\chi_j(u^{-1}\sigma)
			\langle Q_{\Sigma,K_\ell}e_\sigma,e_\sigma\rangle.
		\]
		If \(\operatorname{supp}\chi_j\subseteq B(0,A_j)\), integrating
		this estimate over \(B(0,R)\) gives
		\begin{equation}\label{eq:beta-orbital-bound}
			\frac1{|B(0,R)|}
			\int_{B(0,R)}
			\beta_j(T_u\Sigma)^2\,du
			\leq
			\frac{\|\chi_j\|_{L^1(\cN)}}{|B(0,R)|}
			\tr\bigl(
			Q_{\Sigma,K_\ell}D_{\Sigma,R}Q_{\Sigma,K_\ell}
			\bigr)
			+
			o(1),
		\end{equation}
		where the error comes from the corona
		\(B(0,R+A_j)\setminus B(0,R-A_j)\). Applying Lemma~\ref{lem:sam-trace-estimate} to \(\Sigma\) and
		\(K_\ell\), and using \eqref{eq:beta-ergodic-average} and
		\eqref{eq:beta-orbital-bound}, we obtain
		\[
			\int_{W(\Gamma)}
			\beta_j(\Delta)^2\,d\mu_{\mathrm{low}}(\Delta)
			\leq
			\|\chi_j\|_{L^1(\cN)}
			\bigl(d_K-d_{K_\ell}\bigr).
		\]
		Letting \(\ell\to\infty\), we conclude that
		\(\beta_j=0\) almost everywhere. Intersecting the corresponding
		conull sets over \(j\geq1\), fix \(\Delta\) such that
		\(\beta_j(\Delta)=0\) for every \(j\). If \(0\neq c\in\ker R_{\Delta,K,2}^*\), normalize \(c\) so that
		\(\|c\|_{\ell^2(\Delta)}=1\). Then, by the definition of
		\(\beta_j\),
		\[
			\sum_{\delta\in\Delta}
			\chi_j(\delta)|c_\delta|^2
			\leq
			\beta_j(\Delta)^2
			=
			0
		\]
		for every \(j\). Since \(\chi_j\rightarrow1\), monotone convergence
		gives \(\|c\|_{\ell^2(\Delta)}^2=0\), a contradiction.
	\end{proof}
	
	\section{Interpolation at Critical Density}\label{sec:critical-interpolation}
	
	In this section, we prove Theorem~\ref{thm:critical-interpolation}. We first present an approach based on Hilbert space techniques, which yields only a partial result and motivates the development of a genuinely non-Hilbertian proof. Fix \(1<p<\infty\), and let \(\cU_p\) be the subset of \(W(\Gamma)\) on which sampling fails. By way of contradiction, suppose that there exists \(\Delta_0\in\operatorname{supp}\mu_{\mathrm{up}}\cap\cU_p\). Since \(\cU_p\) is open and \(\Delta_0\in\operatorname{supp}\mu_{\mathrm{up}}\), one has \(\mu_{\mathrm{up}}(\cU_p)>0\). Proposition~\ref{prop:int-inv-erg-measure} and the pointwise ergodic theorem, together with a separation argument, yield a configuration \(\Sigma\in\operatorname{supp}\mu_{\mathrm{up}}\), a separated set \(\Theta\subseteq\cN\setminus\Sigma\), constants \(c,C,\delta>0\), and functions \((f_u)_{u\in\Theta}\subseteq\PW{K}{p}\) such that
	\[
		\lim_{R\to\infty}\frac{\#(\Sigma\cap 	B(0,R))}{|B(0,R)|}=D^+(\Gamma)=d_K,
		\qquad
		\limsup_{R\to\infty}\frac{\#(\Theta\cap B(0,R))}{|B(0,R)|}\geq c,
		\qquad
		\operatorname{dist}(\Theta,\Sigma)\geq\delta,
	\]
	and
	\begin{equation}\label{eq:support-proof-correctors}
		f_u|_\Sigma=0,\qquad f_u(u)=1,\qquad \|f_u\|_{L^p(\cN)}\leq C
		\quad\text{for every }u\in\Theta.
	\end{equation}
	For every sufficiently small \(\varepsilon>0\) and \(u\in\Theta\), multiplying \(f_u\) by a suitable translate of a Schwartz function with spectral support in \(\{0\}_\varepsilon\), and using Hölder's inequality, we obtain
	\[
		\inf_{u\in\Theta}\|Q_\Sigma^{K_\varepsilon}k_u^{K_\varepsilon}\|_{L^2(\cN)}
		\gtrsim
		\begin{cases}
			1,&1<p\leq2,\\
			\varepsilon^{(n+m)(\frac12-\frac1p)},&p>2.
		\end{cases}
	\]
	On the other hand, since \(\Sigma\) is also interpolating for \(\PW{K_\varepsilon}{2}\), and since \(\Theta\) is separated and has positive upper centered density, Lemmas~\ref{lem:uniform-convolution-identity} and~\ref{lem:int-trace-estimate} give
	\[
		\inf_{u\in\Theta}\|Q_\Sigma^{K_\varepsilon}k_u^{K_\varepsilon}\|_{L^2(\cN)}^2
		\lesssim
		d_{K_\varepsilon}-d_K
		\lesssim
		\varepsilon.
	\]
	In the one-dimensional Euclidean setting, i.e., when \(n=0\) and \(m=1\), these estimates are incompatible for every \(1<p<\infty\), thus proving Theorem~\ref{thm:critical-interpolation} in this setting (cf.~\cite{Seip1995}). In all other cases, these estimates are incompatible only when \(1<p<2(n+m)/(n+m-1)\), yielding a partial version of Theorem~\ref{thm:critical-interpolation}. A refinement of the argument also covers the endpoint. Unfortunately, we could not push this method beyond this range. This limitation highlights the need for a genuinely non-Hilbertian strategy. 
	
	The idea is the following. Fix a test function \(\phi\in\cS(\cN)\cap\PW{K}{p}\) with \(\|\phi\|_{L^p(\cN)}=1\), suppose that \(\Gamma\) is interpolating for \(\PW{K}{p}\) with interpolation bound \(M\), and let \(\Sigma\in W(\Gamma)\). Then, by Proposition~\ref{prop:interpolation-weak-limits}, \(\Sigma\) is also interpolating with the same bound. If \(\Sigma\) were also sampling, and hence completely interpolating for \(\PW{K}{p}\), we would necessarily have
	\[
		\|(\cL_b\phi)|_\Sigma\|_{\ell^p(\Sigma)}
		\geq
		M^{-1}\|\cL_b\phi\|_{L^p(\cN)}
		=
		M^{-1}
	\]
	for every \(b\in\Sigma\). We therefore fix \(0<\alpha<M^{-1}\) and define \(\cB(\Sigma)\) as the set of points \(b\in\Sigma\) for which the left-hand side of the above inequality is at most \(\alpha\). More precisely, since \(\|(\cL_b\phi)|_\Sigma\|_{\ell^p(\Sigma)}=\|\phi|_{T_b\Sigma}\|_{\ell^p(T_b\Sigma)}\), it is not the point \(b\) itself that is ``bad'', but rather the sequence translated by \(b^{-1}\), with respect to the test function \(\phi\). Our aim is to show that \(\mu_{\mathrm{up}}\)-almost every \(\Sigma\in W(\Gamma)\) has no such ``bad'' points.
	
	\begin{lem}\label{lem:int-single-test}
		Let \(K\subseteq\Lambda_+\) be compact and convex with
		non-empty interior, let \(2<p<\infty\), and let
		\(\Gamma\subseteq\cN\) be a uniformly separated interpolating
		sequence for \(\PW{K}{p}\) with critical upper density.
		Let \(M>0\) be an interpolation bound for \(\Gamma\). Let \(\mu_{\mathrm{up}}\) be an invariant ergodic Borel probability measure on \(W(\Gamma)\) provided by Proposition~\ref{prop:int-inv-erg-measure}. Fix \(\phi\in\cS(\cN)\cap\PW{K}{p}\) with \(\|\phi\|_{L^p(\cN)}=1\), and let \(0<\alpha<M^{-1}\). For every \(\Sigma\in W(\Gamma)\), define
		\[
			\cB(\Sigma)
			:=
			\left\{
			b\in\Sigma:
			\|\phi(b^{-1}\cdot)|_\Sigma\|_{\ell^p(\Sigma)}
			\leq\alpha
			\right\}.
		\]
		Then \(\cB(\Sigma)=\varnothing\) for
		\(\mu_{\mathrm{up}}\)-almost every
		\(\Sigma\in W(\Gamma)\).
	\end{lem}
	
	The map \(\Sigma\mapsto\cB(\Sigma)\) may be viewed as a stationary thinning of the random configuration distributed according to \(\mu_{\mathrm{up}}\). In these terms, the above statement is equivalent to saying that the resulting stationary point process has intensity \(\rho_\cB=0\). Our first approach relied on ergodicity and marked configuration spaces to show that \(\rho_\cB>0\) leads to a contradiction. The present approach is much more direct: it still relies on ergodicity but avoids the formalism of point processes and marked configuration spaces by working on the translation hull.
	
	\begin{proof}
		
		\emph{\bf Step 1.} In this step, we use ergodicity to fix a configuration \(\Sigma\in W(\Gamma)\) with suitable properties, establish uniform estimates for the tails of the translates of \(\phi\), and select finite well-separated subsets \(I_j\subseteq\cB(\Sigma)\) whose cardinality is comparable to the volume of \(B(0,j)\).
		
		Suppose, by contradiction, that \(\mu_{\mathrm{up}}(\cB):=\mu_{\mathrm{up}}\left(\left\{\Delta\in W(\Gamma):\cB(\Delta)\neq\varnothing\right\}\right)>0\). Choose \(\eta>0\) such that \(\kappa:=M(\alpha+\eta)<1\). By Propositions~\ref{prop:interpolation-transfer},
		\ref{prop:interpolation-weak-limits}
		and~\ref{prop:int-L2-uniqueness}, there exists
		a \(\mu_{\mathrm{up}}\)-conull Borel set \(G\subseteq W(\Gamma)\)
		consisting entirely of uniqueness sets for \(\PW{K}{2}\). For every integer \(j\geq1\), set
		\[
			E_j:=
			\left\{\Delta\in W(\Gamma):
			\cB(\Delta)\cap\overline{B(0,j)}\neq\varnothing
			\right\}.
		\]
		To show that this set is measurable, first observe that, by local matching (Lemma~\ref{lem:local-matching}) and the uniform decay of the tails of the restrictions of \(\phi\), the map \((\Delta,b)\mapsto\|(\cL_b\phi)|_\Delta\|_{\ell^p(\Delta)}\) is continuous on the closed space \(\{(\Delta,b)\in W(\Gamma)\times\cN:b\in\Delta\}\). Now notice that \(E_j\) is even closed, since it is the projection onto \(W(\Gamma)\) of the compact set \(\{(\Delta,b)\in W(\Gamma)\times\overline{B(0,j)}:b\in\cB(\Delta)\}\).
		
		Since
		\[
			G\cap\left\{\Delta\in W(\Gamma):
			\cB(\Delta)\neq\varnothing\right\}
			=
			\bigcup_{j\geq1}(G\cap E_j),
		\]
		and the set on the left-hand side has positive measure, there exists an integer \(H\geq1\) such that \(\mu_{\mathrm{up}}(G\cap E_H)>0\). By inner regularity, we may therefore choose a compact set \(C\subseteq G\cap E_H\) such that \(\mu_{\mathrm{up}}(C)>0\). Set
		\[
			C_*:=
			\left\{
			T_z\Delta:
			\Delta\in C,\ z\in\overline{B(0,H)}
			\right\}.
		\]
		By Lemma~\ref{lem:compact-separated-configurations}, \(C_*\) is a compact subset of \(W(\Gamma)\). Moreover, it consists entirely of uniqueness sets for \(\PW{K}{2}\).
		
		By the pointwise ergodic theorem (Theorem~\ref{thm:pointwise-ergodic}) applied to the characteristic function \(\mathbf1_C\), we may fix \(\Sigma\in W(\Gamma)\) such that
		\[
			\frac{|C_j|}{|B(0,j)|}
			\longrightarrow\mu_{\mathrm{up}}(C)>0
		\]
		as \(j\to\infty\), where \(C_j:=\{u\in B(0,j):T_u\Sigma\in C\}\). In particular, for every sufficiently large \(j\), we have \(|C_j|\geq\frac{\mu_{\mathrm{up}}(C)}{2}|B(0,j)|\). Notice that, by the invariance of \(\cB\), for every \(u\in C_j\), there exists \(b\in\cB(\Sigma)\cap u\overline{B(0,H)}\) such that \(T_b\Sigma\in C_*\).
		
		For \(L\geq1\), consider the nonnegative matrix \(K_{\sigma b}:=|\phi(b^{-1}\sigma)|\mathbf1_{\{d(b,\sigma)\geq L\}}\), with \(\sigma,b\in\Sigma\), and set
		\[
			r_L
			:=
			\sup_{\sigma\in\Sigma}
			\sum_{b\in\Sigma}K_{\sigma b},
			\qquad
			s_L
			:=
			\sup_{b\in\Sigma}
			\sum_{\sigma\in\Sigma}K_{\sigma b}.
		\]
		Both quantities tend to zero as \(L\to\infty\). Indeed, for every \(N>0\), the Schwartz decay of \(\phi\) gives \(|\phi(x)|\leq C_N(1+d(0,x))^{-N}\), while the uniform separation of \(\Sigma\) bounds the number of its points in every dyadic annulus by a fixed multiple of its volume. Since \(|B(0,R)|\simeq R^{(n+m)/\theta}\), summing over dyadic annuli outside \(B(0,L)\) gives \(r_L+s_L\leq C_N'L^{(n+m)/\theta-N}\) whenever \(N>(n+m)/\theta\). We choose \(L\) sufficiently large that \(r_L^{1-1/p}s_L^{1/p}\leq\eta\).
		
		For every sufficiently large integer \(j>H\), choose a maximal subset
		\[
		I_j\subseteq
		\left\{
		b\in\cB(\Sigma)\cap B(0,j):
		T_b\Sigma\in C_*
		\right\}
		\]
		such that \(d(b,c)>3L\) for every pair of distinct points \(b,c\in I_j\). By the preceding observations, for every \(u\in C_{j-H}\), there exists \(b\in\cB(\Sigma)\cap B(0,j)\) such that \(d(u,b)\leq H\) and \(T_b\Sigma\in C_*\). By maximality of \(I_j\), there exists \(c\in I_j\) such that \(d(b,c)\leq3L\), and hence \(d(u,c)\leq H+3L\). Consequently,
		\[
			C_{j-H}
			\subseteq
			\bigcup_{b\in I_j}b\overline{B(0,H+3L)}.
		\]
		It follows that, for every sufficiently large \(j\),
		\[
			\frac{\mu_{\mathrm{up}}(C)}{2}|B(0,j-H)|
			\leq
			|C_{j-H}|
			\leq
			\#I_j\,|B(0,H+3L)|.
		\]
		On the other hand, since \(I_j\subseteq\Sigma\cap B(0,j)\) and \(\Sigma\) is uniformly separated, we have \(\#I_j\lesssim |B(0,j)|\). Thus, setting \(N_j:=\#I_j\), we obtain
		\begin{equation}\label{eq:Step1-cardinality}
			N_j\asymp|B(0,j)|
		\end{equation}
		as \(j\to\infty\).
		
		\emph{\bf Step 2.} In this step, we establish uniform estimates for the restrictions to \(\Sigma\) of finite signed sums of translates of \(\phi\) centred at points of \(I_j\).
		
		For \(b\in\Sigma\), write \(\phi_b:=\cL_b\phi\). For every \(j\) and every choice of signs \(s_b\in\{-1,1\}\), \(b\in I_j\), we claim that
		\begin{equation}\label{eq:Step2-estimate}
			\left\|
			\sum_{b\in I_j}s_b\phi_b|_\Sigma
			\right\|_{\ell^p(\Sigma)}
			\leq
			(\alpha+\eta)N_j^{1/p}.
		\end{equation}
		For every \(b\in I_j\), split \(\phi_b|_\Sigma\) into its restriction to \(B(b,L)\) and its tail outside this ball. By construction of \(I_j\), the balls \(B(b,L)\), \(b\in I_j\), are pairwise disjoint, and hence the corresponding restrictions have disjoint supports in \(\Sigma\). Moreover, \(b\in I_j\subseteq\cB(\Sigma)\), so \(\|\phi_b|_\Sigma\|_{\ell^p(\Sigma)}\leq\alpha\). Therefore
		\begin{equation}\label{eq:Step2-inside-estimate}
			\left\|
			\sum_{b\in I_j}
			s_b\phi_b|_{\Sigma\cap B(b,L)}
			\right\|_{\ell^p(\Sigma)}
			\leq
			\alpha N_j^{1/p},
		\end{equation}
		where the restrictions are understood to be extended by zero to \(\Sigma\).
		
		By the discrete Schur test (see e.g. \cite[Appendix~A.2]{GrafakosModernFourierAnalysis}), the matrix \((K_{\sigma b})_{\sigma\in\Sigma,b\in I_j}\) defines a bounded operator from \(\ell^p(I_j)\) to \(\ell^p(\Sigma)\) with norm at most \(\eta\). Consequently, observing that the absolute value of the sum of the tails is pointwise bounded by the image of \((|s_b|)_{b\in I_j}\) under this operator, we obtain
		\begin{equation}\label{eq:Step2-outside-estimate}
			\left\|
			\sum_{b\in I_j}
			s_b\phi_b|_{\Sigma\setminus B(b,L)}
			\right\|_{\ell^p(\Sigma)}
			\leq
			\eta N_j^{1/p}.
		\end{equation}
		Combining the preceding two estimates gives \eqref{eq:Step2-estimate}.
		
		\emph{\bf Step 3.} In this step, we exploit the interpolation property of \(\Sigma\) and a randomization argument to construct interpolating functions satisfying a uniform mixed-norm estimate.
		
		Since \(\Sigma\) is interpolating for \(\PW{K}{p}\) with interpolation bound \(M\), by \eqref{eq:Step2-estimate}, for every \(j\) and every sign pattern \(s=(s_b)_{b\in I_j}\in\{-1,1\}^{I_j}\), there exists \(F_{j,s}\in\PW{K}{p}\) such that
		\begin{equation}\label{eq:Step3-interpolating-functions}
			F_{j,s}|_\Sigma
			=
			\sum_{b\in I_j}s_b\phi_b|_\Sigma,
			\qquad
			\text{and}
			\qquad
			\|F_{j,s}\|_{L^p(\cN)}
			\leq
			M(\alpha+\eta)N_j^{1/p}
			=
			\kappa N_j^{1/p}.
		\end{equation}
		
		For fixed \(j\), endow the finite set \(\{-1,1\}^{I_j}\) with its uniform probability measure and denote the corresponding expectation by \(\mathbb E_s\). Thus the coordinate maps \(s\mapsto s_b\), \(b\in I_j\), are independent random variables taking the values \(1\) and \(-1\) with equal probability, and satisfy \(\mathbb E_s(s_bs_c)=\delta_{bc}\). For \(b\in I_j\), define
		\[
			g_{j,b}
			:=
			\mathbb E_s(s_bF_{j,s})
			=
			2^{-N_j}
			\sum_{s\in\{-1,1\}^{I_j}}s_bF_{j,s}
			\in\PW{K}{p}.
		\]
		Moreover, for every \(\sigma\in\Sigma\),
		\begin{equation}\label{Step3:gjb-phib-Gamma}
			g_{j,b}(\sigma)
			=
			\mathbb E_s\bigl(s_bF_{j,s}(\sigma)\bigr)
			=
			\sum_{c\in I_j}
			\mathbb E_s(s_bs_c)\phi(c^{-1}\sigma)
			=
			\phi_b(\sigma).
		\end{equation}
		
		For every \((\zeta,x)\in\cN\), the quantities \(g_{j,b}(\zeta,x)\) are the Fourier coefficients of the function \(s\mapsto F_{j,s}(\zeta,x)\) with respect to the orthonormal system \((s\mapsto s_b)_{b\in I_j}\). Bessel's inequality therefore gives
		\[
			\sum_{b\in I_j}|g_{j,b}(\zeta,x)|^2
			\leq
			\mathbb E_s\left[|F_{j,s}(\zeta,x)|^2\right].
		\]
		Since \(p/2>1\), Jensen's inequality yields
		\[
			\left(
			\sum_{b\in I_j}|g_{j,b}(\zeta,x)|^2
			\right)^{p/2}
			\leq
			\left(
			\mathbb E_s|F_{j,s}(\zeta,x)|^2
			\right)^{p/2}
			\leq
			\mathbb E_s\left[|F_{j,s}(\zeta,x)|^p\right].
		\]
		Integrating over \(\cN\), applying Tonelli's theorem, and using~\eqref{eq:Step3-interpolating-functions}, we obtain
		\begin{equation}\label{eq:Step3:mixed-L2p-estimate}
			\int_{\cN}
			\left(
			\sum_{b\in I_j}|g_{j,b}(\zeta,x)|^2
			\right)^{p/2}
			\,d\zeta\,dx
			\leq
			\mathbb E_s
			\left[\|F_{j,s}\|_{L^p(\cN)}^p\right]
			\leq
			\kappa^pN_j.
		\end{equation}
		Moreover, since \(p>2\), we get
		\begin{equation}\label{eq:Step3-lp-estimate}
			\sum_{b\in I_j}
			\|g_{j,b}\|_{L^p(\cN)}^p
			\leq
			\int_{\cN}
			\left(
			\sum_{b\in I_j}|g_{j,b}(\zeta,x)|^2
			\right)^{p/2}
			\,d\zeta\,dx
			\leq
			\kappa^pN_j.
		\end{equation}
		
		\emph{\bf Step 4.} In this step, we select a sequence of points \(b_j\in I_j\) such that the corresponding centred functions satisfy uniform \(L^p\) and local \(L^2\) estimates, and obtain a contradiction by passing to the limit and exploiting the uniqueness property.
		
		Since \(I_j\subseteq B(0,j)\), we have \(B(b,j)\subseteq B(0,2j)\) for every \(b\in I_j\). Hence, by Hölder's inequality and \eqref{eq:Step3:mixed-L2p-estimate}, we obtain
		\[
		\begin{aligned}
			\sum_{b\in I_j}\|g_{j,b}\|_{L^2(B(b,j))}^2
			&\leq
			\int_{B(0,2j)}
			\sum_{b\in I_j}|g_{j,b}(v)|^2\,dv\\
			&\leq
			|B(0,2j)|^{1-2/p}
			\left(
			\int_\cN
			\left(
			\sum_{b\in I_j}|g_{j,b}(v)|^2
			\right)^{p/2}
			\,dv
			\right)^{2/p}\\
			&\leq
			\kappa^2|B(0,2j)|^{1-2/p}N_j^{2/p}.
		\end{aligned}
		\]
		Since \(|B(0,2j)|\asymp|B(0,j)|\asymp N_j\), there exists a constant \(C_1>0\), independent of \(j\), such that
		\begin{equation}\label{eq:Step4-local-L2-estimate}
			\sum_{b\in I_j}
			\|g_{j,b}\|_{L^2(B(b,j))}^2
			\leq C_1N_j.
		\end{equation}
		
		Fix \(t\in(\kappa,1)\) and, for a given \(j\), define \(A_t:=\left\{b\in I_j:\|g_{j,b}\|_{L^p(\cN)}\leq t\right\}\). By \eqref{eq:Step3-lp-estimate}, we have \(\#A_t\geq(1-(\kappa/t)^p)N_j\). Consequently, by \eqref{eq:Step4-local-L2-estimate},
		\[
			\sum_{b\in A_t}
			\|g_{j,b}\|_{L^2(B(b,j))}^2
			\leq
			\frac{C_1}{1-(\kappa/t)^p}\#A_t.
		\]
		We may therefore choose \(b_j\in A_t\) such that
		\[
			\|g_{j,b_j}\|_{L^p(\cN)}\leq t
			\qquad
			\text{and}
			\qquad
			\|g_{j,b_j}\|_{L^2(B(b_j,j))}^2
			\leq
			\frac{C_1}{1-(\kappa/t)^p}.
		\]
		
		Setting \(h_j:=\cL_{b_j^{-1}}g_{j,b_j}\) and \(\Delta_j:=T_{b_j}\Sigma\), we have \(h_j\in\PW{K}{p}\) and \(\Delta_j\in C_*\). By translation invariance, the same norm estimates as above hold for \(h_j\), with \(B(b_j,j)\) replaced by \(B(0,j)\). Moreover, identity \eqref{Step3:gjb-phib-Gamma} implies \(h_j|_{\Delta_j}=\phi|_{\Delta_j}\).
		
		By compactness of \(C_*\) and reflexivity of \(\PW{K}{p}\), passing to a subsequence, we may assume that \(\Delta_j\xrightarrow{w}\Delta\in C_*\) and that \(h_j\) converges weakly to \(h\) in \(\PW{K}{p}\). We clearly have \(\|h\|_{L^p(\cN)}\leq t<1\). Since point evaluations are continuous on \(\PW{K}{p}\), the weak convergence of \(h_j\) implies pointwise convergence to \(h\). Hence, by Fatou's lemma, we have \(h\in\PW{K}{2}\). Moreover, by Lemma~\ref{lem:uniform-convolution-identity} and Young's inequality, the uniform \(L^p\)-bound on \(h_j\) implies that the functions \(h_j\) are equicontinuous. Consequently, the identities \(h_j|_{\Delta_j}=\phi|_{\Delta_j}\) pass to the limit, yielding \(h|_\Delta=\phi|_\Delta\). Since \(\Delta\in C_*\) is a uniqueness set for \(\PW{K}{2}\) and \(h,\phi\in\PW{K}{2}\), we conclude that \(h=\phi\). But then \(1=\|\phi\|_{L^p(\cN)}=\|h\|_{L^p(\cN)}\leq t<1\), a contradiction.
	\end{proof}
	
	We are finally able to prove Theorem~\ref{thm:critical-interpolation}.
	
	\begin{proof}[Proof of Theorem~\ref{thm:critical-interpolation}]
		Apply Proposition~\ref{prop:int-inv-erg-measure} to \(\Gamma\), and fix an invariant ergodic Borel probability measure \(\mu_{\mathrm{up}}\) on \(W(\Gamma)\). This choice depends only on \(\Gamma\) and, in particular, is independent of \(p\) and of the interpolation properties below. 
		
		Now fix \(1<p<\infty\), and assume that \(\Gamma\) is interpolating for \(\PW{K}{p}\). We first show that \(\mu_{\mathrm{up}}\)-almost every \(\Sigma\in W(\Gamma)\) is completely interpolating for \(\PW{K}{p}\). Let \(M\) be an interpolation bound for \(\Gamma\). Proposition~\ref{prop:int-L2-uniqueness} yields the case \(p\leq2\). When \(p>2\), by Lemma~\ref{lem:Schwartz-PWKp}, we may choose a countable family of unit-norm functions \((\phi_j)_{j\geq1}\subseteq\cS(\cN)\cap\PW{K}{p}\) which is dense in the unit sphere of \(\PW{K}{p}\). Suppose that
		\begin{equation}\label{eq:critical-desired-sampling}
			\|f|_\Sigma\|_{\ell^p(\Sigma)}
			\geq
			M^{-1}\|f\|_{L^p(\cN)},
			\qquad
			f\in\PW{K}{p},
		\end{equation}
		fails on a Borel set \(G\subseteq W(\Gamma)\) with
		\(\mu_{\mathrm{up}}(G)>0\). By Proposition~\ref{prop:int-L2-uniqueness}, after replacing \(G\) with its intersection with a \(\mu_{\mathrm{up}}\)-conull set, we may assume that every \(\Sigma\in G\) is a uniqueness set for \(\PW{K}{2}\), and hence is nonempty.
		
		Fix \(\Sigma \in G\). There exists \(f_\Sigma\in\PW{K}{p}\) such that \(\|f_\Sigma\|_{L^p(\cN)}=1\) and \(\|f_\Sigma|_\Sigma\|_{\ell^p(\Sigma)}<M^{-1}\). Choose a point \(\sigma\in\Sigma\). The family \((\cL_\sigma\phi_j)_{j\geq1}\) is still dense in the unit sphere of \(\PW{K}{p}\). The uniform restriction bound and the strict inequality above therefore give \(j\geq1\) and \(\alpha\in\bbQ\cap(0,M^{-1})\) such that \(\|(\cL_\sigma\phi_j)|_\Sigma\|_{\ell^p(\Sigma)}<\alpha\). The preceding inequality shows that \(\sigma\in\cB_{j,\alpha}(\Sigma)\), where this is the set defined in Lemma~\ref{lem:int-single-test}. Therefore
		\[
			G
			\subseteq
			\bigcup_{\substack{j\geq1\\
					\alpha\in\bbQ\cap(0,M^{-1})}}
			\left\{
			\Delta\in W(\Gamma):
			\cB_{j,\alpha}(\Delta)\neq\varnothing
			\right\}.
		\]
		By Lemma~\ref{lem:int-single-test}, for every \(j\geq1\) and every \(\alpha\in\bbQ\cap(0,M^{-1})\),
		\(\cB_{j,\alpha}(\Delta)\) is empty for
		\(\mu_{\mathrm{up}}\)-almost every \(\Delta\in W(\Gamma)\). Since
		the union above is countable, it follows that
		\(\mu_{\mathrm{up}}(G)=0\), a contradiction. Consequently,
		\eqref{eq:critical-desired-sampling} holds for
		\(\mu_{\mathrm{up}}\)-almost every \(\Sigma\in W(\Gamma)\).
		
		The configurations of \(\operatorname{supp}\mu_{\mathrm{up}}\) satisfying \eqref{eq:critical-desired-sampling} form a dense subset. By the observation after Proposition~\ref{prop:sampling-weak-limits}, \eqref{eq:critical-desired-sampling} holds for every \(\Sigma\in\operatorname{supp}\mu_{\mathrm{up}}\).
		
		By Proposition~\ref{prop:interpolation-weak-limits}, every \(\Sigma\in W(\Gamma)\) is interpolating. Therefore, every \(\Sigma\in\operatorname{supp}\mu_{\mathrm{up}}\) is both sampling and interpolating for \(\PW{K}{p}\), and hence completely interpolating.
	\end{proof}
	
	\section{Sampling at Critical Density}\label{sec:critical-sampling}
	
	In this section, we prove Theorem~\ref{thm:critical-sampling}. Dualizing the Hilbert space argument outlined at the beginning of Section~\ref{sec:critical-interpolation} yields only a partial result, covering the conjugate range \(\frac{2(n+m)}{n+m+1} \leq p < \infty\). This limitation again highlights the need for genuinely non-Hilbertian techniques. The proof of the full statement of Theorem~\ref{thm:critical-sampling} follows by dualizing the non-Hilbertian argument used for Theorem~\ref{thm:critical-interpolation}.
	
	For each fixed \(1<p<2\), let \((h_r)_{r\geq1}\) be a sequence in \(\cS(\cN)\cap Z_{p'}\) which is dense in \(Z_{p'}\). The idea is the following. Fix \(L,r\geq1\), suppose that \(\Gamma\) is sampling for \(\PW{K}{p}\) with lower sampling bound \(A\), and let \(\Sigma\in W(\Gamma)\). Then, by Proposition~\ref{prop:sampling-weak-limits}, \(\Sigma\) is also sampling with the same bound. If \(\Sigma\) were also interpolating, and hence completely interpolating for \(\PW{K}{p}\), we would necessarily have
	\[
		\|R_{\Sigma,K,p}^*c\|_{(\PW{K}{p})^*}
		\geq
		A\|c\|_{\ell^{p'}(\Sigma)}
	\]
	for every \(c\in\ell^{p'}(\Sigma)\). In particular, since \(h_r\in Z_{p'}\) and \(Z_{p'}\) is left-translation invariant, we would have
	\[
		\|\Phi_{\Sigma,c}-\cL_bh_r\|_{L^{p'}(\cN)}
		\geq
		\|R_{\Sigma,K,p}^*c\|_{(\PW{K}{p})^*}
		\geq A
	\]
	for every \(b\in\Sigma\) and every finitely supported \(c\in\ell^{p'}(\Sigma)\) with \(\|c\|_{\ell^{p'}(\Sigma)}=1\). We therefore define \(\cB_{L,r}(\Sigma)\) as the set of points \(b\in\Sigma\) for which there exists such a coefficient sequence \(c\), supported in \(\Sigma\cap\overline{B(b,L)}\), for which the left-hand side of the above inequality is at most \(A/2\). More precisely, since \(\|\Phi_{\Sigma,c}-\cL_bh_r\|_{L^{p'}(\cN)}=\|\Phi_{T_b\Sigma,\widehat c}-h_r\|_{L^{p'}(\cN)}\), where \(\widehat c_\delta:=c_{b\delta}\) for every \(\delta\in T_b\Sigma\), it is not the point \(b\) itself that is ``bad'', but rather the sequence translated by \(b^{-1}\), with respect to the test function \(h_r\). Our aim is to show that \(\mu_{\mathrm{low}}\)-almost every \(\Sigma\in W(\Gamma)\) has no such ``bad'' points.
	
	\begin{lem}\label{lem:sampling-single-test}
		Let \(K\subseteq\Lambda_+\) be compact and convex with non-empty interior, let \(1<p<2\), and let \(\Gamma\subseteq\cN\) be a uniformly separated sampling sequence for \(\PW{K}{p}\) with critical lower density. Let \(A>0\) be a lower sampling bound for \(\Gamma\). Let \(\mu_{\mathrm{low}}\) be an invariant ergodic Borel probability measure on \(W(\Gamma)\) provided by Proposition~\ref{prop:sam-inv-erg-measure}. For \(L,r\geq1\) and \(\Delta\in W(\Gamma)\), define
		\[
			\cB_{L,r}(\Delta)
			:=
			\left\{
			b\in\Delta:
			\begin{array}{l}
				\exists c\in\ell^{p'}(\Delta)
				\text{ such that }
				\|c\|_{\ell^{p'}(\Delta)}=1,\\
				\supp c\subseteq
				\Delta\cap\overline{B(b,L)}
				\text{ and }
				\|\Phi_{\Delta,c}-\cL_bh_r\|_{L^{p'}(\cN)}
				\leq A/2
			\end{array}
			\right\}.
		\]
		Then, for every \(L,r\geq1\), one has
		\(\cB_{L,r}(\Delta)=\varnothing\) for
		\(\mu_{\mathrm{low}}\)-almost every \(\Delta\in W(\Gamma)\).
	\end{lem}
	
	As in the interpolation case, the map \(\Sigma\mapsto\cB_{L,r}(\Sigma)\) may be viewed as a stationary thinning of the random configuration distributed according to \(\mu_{\mathrm{low}}\). The above statement is therefore equivalent to saying that the resulting stationary point process has zero intensity. Here again, our present approach avoids the formalism of point processes and marked configuration spaces.
	
	\begin{proof}
		
		\emph{\bf Step 1.} In this step, we use ergodicity to fix a configuration \(\Sigma\in W(\Gamma)\) with suitable properties, construct a family of functions \((\phi_b)_{b\in\cB(\Sigma)}\) satisfying uniform tail estimates, and select finite well-separated subsets \(I_j\subseteq\cB(\Sigma)\) of cardinality comparable to the volume of \(B(0,j)\).
		
		Fix \(L,r\ge1\). From now on, we omit these parameters in the subscripts. Suppose, by contradiction, that \(\mu_{\mathrm{low}}(\cB):=\mu_{\mathrm{low}}\left(\left\{\Delta\in W(\Gamma):\cB(\Delta)\neq\varnothing\right\}\right)>0\). By Propositions~\ref{prop:sampling-transfer},
		\ref{prop:sampling-weak-limits} and~\ref{prop:sam-Hilbert-completeness}, there exists a Borel set \(G\subseteq W(\Gamma)\) such that \(\mu_{\mathrm{low}}(G)=1\) and
		\(\ker R_{\Delta,K,2}^*=\{0\}\) for every \(\Delta\in G\). For every integer \(j\geq1\), set
		\[
			E_j:=
			\left\{\Delta\in W(\Gamma):
			\cB(\Delta)\cap\overline{B(0,j)}\neq\varnothing
			\right\}.
		\]
		To see that \(E_j\) is closed, let \((\Delta_k)_k\subseteq E_j\) converge weakly to \(\Delta\), and choose \(b_k\in\cB(\Delta_k)\cap\overline{B(0,j)}\) with corresponding coefficients \(c^{(k)}\). By compactness, local matching (Lemma~\ref{lem:local-matching}), and the common support and norm bounds on \(c^{(k)}\), passing to a subsequence, we obtain \(b\in\Delta\cap\overline{B(0,j)}\) and a limiting sequence \(c\) with \(\|c\|_{\ell^{p'}(\Delta)}=1\) and \(\supp c\subseteq\Delta\cap\overline{B(b,L)}\). By continuity of translations in \(L^{p'}(\cN)\), we obtain \(\|\Phi_{\Delta,c}-\cL_bh_r\|_{L^{p'}(\cN)}\leq A/2\), and hence \(\Delta\in E_j\).
		
		Since
		\[
			G\cap\left\{\Delta\in W(\Gamma):
			\cB(\Delta)\neq\varnothing\right\}
			=
			\bigcup_{j\geq1}(G\cap E_j),
		\]
		and the set on the left-hand side has positive measure, there exists an integer \(H\geq1\) such that \(\mu_{\mathrm{low}}(G\cap E_H)>0\). By inner regularity, we may therefore choose a compact set \(C\subseteq G\cap E_H\) such that \(\mu_{\mathrm{low}}(C)>0\). Set
		\[
			C_*:=
			\left\{
			T_z\Delta:
			\Delta\in C,\ z\in\overline{B(0,H)}
			\right\}.
		\]
		By Lemma~\ref{lem:compact-separated-configurations}, \(C_*\) is a compact subset of \(W(\Gamma)\). Moreover, every \(\Delta\in C_*\) satisfies \(\ker R_{\Delta,K,2}^*=\{0\}\).
		
		By the pointwise ergodic theorem (Theorem~\ref{thm:pointwise-ergodic}) applied to the characteristic function \(\mathbf1_C\), we may fix \(\Sigma\in W(\Gamma)\) such that
		\[
			\frac{|C_j|}{|B(0,j)|}
			\longrightarrow\mu_{\mathrm{low}}(C)>0
		\]
		as \(j\to\infty\), where \(C_j:=\{u\in B(0,j):T_u\Sigma\in C\}\). In particular, for every sufficiently large \(j\), we have \(|C_j|\geq\frac{\mu_{\mathrm{low}}(C)}{2}|B(0,j)|\). Notice that, by the covariance of \(\cB\), for every \(u\in C_j\), there exists \(b\in\cB(\Sigma)\cap u\overline{B(0,H)}\) such that \(T_b\Sigma\in C_*\).
		
		For every \(b\in\cB(\Sigma)\), choose \(c^b\in\ell^{p'}(\Sigma)\) witnessing the membership of \(b\) in \(\cB(\Sigma)\), and define \(\phi_b:=\Phi_{\Sigma,c^b}-\cL_bh_r\). Then
		\[
			\|c^b\|_{\ell^{p'}(\Sigma)}=1,
			\qquad
			\supp c^b
			\subseteq
			\Sigma\cap\overline{B(b,L)},
			\qquad
			\|\phi_b\|_{L^{p'}(\cN)}\leq A/2.
		\]
		Since \(\cL_bh_r\in Z_{p'}\), the function \(\phi_b\) represents the functional \(\ell_{\Sigma,c^b}\). The family \(\{\phi_b(b\,\cdot):b\in\cB(\Sigma)\}\) is bounded in \(\cS(\cN)\). Indeed, each of its elements is a sum of a uniformly bounded number of translates of \(\overline{\tau(\cdot^{-1})}\), with translation parameters \(b^{-1}\sigma\), where \(\sigma\in\Sigma\cap\overline{B(b,L)}\), and coefficients of modulus at most \(1\), minus the fixed function \(h_r\). Consequently, for every \(N\geq0\), there exists \(C_N>0\) such that \(|\phi_b(\zeta,x)|\leq C_N\bigl(1+d(b,(\zeta,x))\bigr)^{-N}\) for every \(b\in\cB(\Sigma)\) and \((\zeta,x)\in\cN\). For \(S\geq L\), define
		\[
			r_S
			:=
			\sup_{(\zeta,x)\in\cN}
			\sum_{\substack{b\in\cB(\Sigma)\\d(b,(\zeta,x))\geq S}}
			|\phi_b(\zeta,x)|,
			\qquad
			s_S
			:=
			\sup_{b\in\cB(\Sigma)}
			\int_{\cN\setminus B(b,S)}
			|\phi_b|.
		\]
		Decomposition into dyadic annuli and the uniform estimate above give \(r_S+s_S\leq C_N'S^{(n+m)/\theta-N}\) for \(N>(n+m)/\theta\). Choose \(S\geq L\) so large that \(r_S^{1/p}s_S^{1/p'}\leq A/4\).
		
		For every sufficiently large integer \(j>H\), choose a maximal subset
		\[
			I_j\subseteq
			\left\{
			b\in\cB(\Sigma)\cap B(0,j):
			T_b\Sigma\in C_*
			\right\}
		\]
		such that \(d(b,c)>3S\) for every pair of distinct points \(b,c\in I_j\). By the preceding observations, for every \(u\in C_{j-H}\), there exists \(b\in\cB(\Sigma)\cap B(0,j)\) such that \(d(u,b)\leq H\) and \(T_b\Sigma\in C_*\). By maximality of \(I_j\), there exists \(c\in I_j\) such that \(d(b,c)\leq3S\), and hence \(d(u,c)\leq H+3S\). Consequently,
		\[
			C_{j-H}
			\subseteq
			\bigcup_{b\in I_j}b\overline{B(0,H+3S)}.
		\]
		It follows that, for every sufficiently large \(j\),
		\[
			\frac{\mu_{\mathrm{low}}(C)}{2}|B(0,j-H)|
			\leq
			|C_{j-H}|
			\leq
			\#I_j\,|B(0,H+3S)|.
		\]
		On the other hand, since \(I_j\subseteq\Sigma\cap B(0,j)\) and \(\Sigma\) is uniformly separated, we have \(\#I_j\lesssim |B(0,j)|\). Thus, setting \(N_j:=\#I_j\), we obtain
		\begin{equation}\label{eq:sampling-Step1-cardinality}
			N_j\asymp|B(0,j)|
		\end{equation}
		as \(j\to\infty\).
		
		\emph{\bf Step 2.} In this step, we establish a uniform \(L^{p'}\)-estimate for finite signed sums of the functions \(\phi_b\), \(b\in I_j\).
		
		Since the balls \(B(b,S)\), \(b\in I_j\), are pairwise disjoint and \(\|\phi_b\|_{L^{p'}(\cN)}\leq A/2\), for every \(j\) and every choice of signs \(s_b\in\{-1,1\}\), \(b\in I_j\), we have
		\[
			\left\|
			\sum_{b\in I_j}
			s_b\phi_b\mathbf 1_{B(b,S)}
			\right\|_{L^{p'}(\cN)}
			\leq
			\frac A2N_j^{1/p'}.
		\]
		As in Step~2 of the proof of Lemma~\ref{lem:int-single-test}, we deal with the remaining term by means of the Schur test; see e.g. \cite[Appendix~A.2]{GrafakosModernFourierAnalysis}. We apply it with Haar measure on \(\cN\), counting measure on \(I_j\), and the kernel \(K_S((\zeta,x),b):=|\phi_b(\zeta,x)|\mathbf 1_{\{d(b,(\zeta,x))\geq S\}}\). This gives
		\[
			\left\|
			\sum_{b\in I_j}
			s_b\phi_b\mathbf 1_{\cN\setminus B(b,S)}
			\right\|_{L^{p'}(\cN)}
			\leq
			r_S^{1/p}s_S^{1/p'}N_j^{1/p'}
			\leq
			\frac A4N_j^{1/p'}.
		\]
		Consequently,
		\begin{equation}\label{eq:sampling-Step2-estimate}
			\left\|
			\sum_{b\in I_j}s_b\phi_b
			\right\|_{L^{p'}(\cN)}
			\leq
			\frac{3A}{4}N_j^{1/p'}.
		\end{equation}
		
		\emph{\bf Step 3.} In this step, we exploit the sampling property of \(\Sigma\) and a randomization argument to construct coefficient sequences satisfying a uniform mixed-norm estimate.
		
		Since \(R_{\Sigma,K,p}\) is bounded below by \(A\), its adjoint \(R_{\Sigma,K,p}^*:\ell^{p'}(\Sigma)\to(\PW{K}{p})^*\) is surjective. Moreover, since \(\phi_b\) represents the functional \(\ell_{\Sigma,c^b}\), by the Hahn--Banach theorem and \eqref{eq:sampling-Step2-estimate}, for every \(j\) and every choice of signs \(s=(s_b)_{b\in I_j}\in\{-1,1\}^{I_j}\), we may choose \(d_{j,s}\in\ell^{p'}(\Sigma)\) such that
		\[
			R_{\Sigma,K,p}^*d_{j,s}
			=
			R_{\Sigma,K,p}^*\left(\sum_{b\in I_j}s_bc^b\right),
			\qquad
			\|d_{j,s}\|_{\ell^{p'}(\Sigma)}
			\leq
			A^{-1}\left\|\sum_{b\in I_j}s_b\phi_b\right\|_{L^{p'}(\cN)}
			\leq
			\frac34N_j^{1/p'}.
		\]
		Endow \(\{-1,1\}^{I_j}\) with the uniform probability measure, and denote the corresponding expectation by \(\mathbb E_s\). For \(b\in I_j\), define \(a_{j,b}:=\mathbb E_s(s_bd_{j,s})\). Since the signs are real and \(\mathbb E_s(s_bs_c)=\delta_{bc}\), we obtain
		\begin{equation}\label{eq:sampling-Step3-adjoint-identity}
			R_{\Sigma,K,p}^*a_{j,b}
			=
			\mathbb E_s\bigl(s_bR_{\Sigma,K,p}^*d_{j,s}\bigr)
			=
			R_{\Sigma,K,p}^*\left(\sum_{b'\in I_j}\mathbb E_s(s_bs_{b'})c^{b'}\right)
			=
			R_{\Sigma,K,p}^*c^b.
		\end{equation}
		For every \(\sigma\in\Sigma\), Bessel's inequality followed by Jensen's inequality yields
		\[
			\left(\sum_{b\in I_j}|a_{j,b}(\sigma)|^2\right)^{p'/2}
			\leq
			\mathbb E_s\bigl[|d_{j,s}(\sigma)|^{p'}\bigr].
		\]
		Summing over \(\sigma\in\Sigma\), we obtain
		\begin{equation}\label{eq:sampling-Step3-ell2p'-estimate}
			\sum_{\sigma\in\Sigma}
			\left(\sum_{b\in I_j}|a_{j,b}(\sigma)|^2\right)^{p'/2}
			\leq
			\mathbb E_s\bigl[\|d_{j,s}\|_{\ell^{p'}(\Sigma)}^{p'}\bigr]
			\leq
			\left(\frac34\right)^{p'}N_j.
		\end{equation}
		Finally, since \(p'>2\),
		\begin{equation}\label{eq:sampling-Step3-ellp'-estimate}
			\sum_{b\in I_j}\|a_{j,b}\|_{\ell^{p'}(\Sigma)}^{p'}
			\leq
			\sum_{\sigma\in\Sigma}
			\left(\sum_{b\in I_j}|a_{j,b}(\sigma)|^2\right)^{p'/2}
			\leq
			\left(\frac34\right)^{p'}N_j.
		\end{equation}
		
		\emph{\bf Step 4.} In this step, we select a sequence of points \(b_j\in I_j\) such that the corresponding centred coefficient sequences satisfy uniform \(\ell^{p'}\) and local \(\ell^2\) estimates, and obtain a contradiction by passing to the limit and exploiting the injectivity of the adjoint restriction operator.
		
		Since \(I_j\subseteq B(0,j)\), we have \(B(b,j)\subseteq B(0,2j)\) for every \(b\in I_j\). Hence, by Hölder's inequality and \eqref{eq:sampling-Step3-ell2p'-estimate}, we obtain
		\[
		\begin{aligned}
			\sum_{b\in I_j}\|a_{j,b}\|_{\ell^2(\Sigma\cap B(b,j))}^2
			&\leq
			\sum_{\sigma\in\Sigma\cap B(0,2j)}
			\sum_{b\in I_j}|a_{j,b}(\sigma)|^2\\
			&\leq
			\bigl(\#(\Sigma\cap B(0,2j))\bigr)^{1-2/p'}
			\left(
			\sum_{\sigma\in\Sigma}
			\left(
			\sum_{b\in I_j}|a_{j,b}(\sigma)|^2
			\right)^{p'/2}
			\right)^{2/p'}\\
			&\leq
			\left(\frac34\right)^2
			\bigl(\#(\Sigma\cap B(0,2j))\bigr)^{1-2/p'}
			N_j^{2/p'}.
		\end{aligned}
		\]
		Since \(\Sigma\) is uniformly separated and \(|B(0,2j)|\asymp|B(0,j)|\asymp N_j\), there exists a constant \(C_1>0\), independent of \(j\), such that
		\begin{equation}\label{eq:sampling-Step4-local-ell2-estimate}
			\sum_{b\in I_j}
			\|a_{j,b}\|_{\ell^2(\Sigma\cap B(b,j))}^2
			\leq C_1N_j.
		\end{equation}
		
		Fix \(t\in(\frac34,1)\) and, for a given \(j\), define \(A_t:=\left\{b\in I_j:\|a_{j,b}\|_{\ell^{p'}(\Sigma)}\leq t\right\}\). By \eqref{eq:sampling-Step3-ellp'-estimate}, we have \(\#A_t\geq\left(1-(3/(4t))^{p'}\right)N_j\). Consequently, by \eqref{eq:sampling-Step4-local-ell2-estimate},
		\[
			\sum_{b\in A_t}
			\|a_{j,b}\|_{\ell^2(\Sigma\cap B(b,j))}^2
			\leq
			\frac{C_1}{1-(3/(4t))^{p'}}\#A_t.
		\]
		We may therefore choose \(b_j\in A_t\) such that
		\[
			\|a_{j,b_j}\|_{\ell^{p'}(\Sigma)}\leq t
			\qquad
			\text{and}
			\qquad
			\|a_{j,b_j}\|_{\ell^2(\Sigma\cap B(b_j,j))}^2
			\leq
			\frac{C_1}{1-(3/(4t))^{p'}}.
		\]
		
		Setting \(\Delta_j:=T_{b_j}\Sigma\), \(\widehat a_j(\delta):=a_{j,b_j}(b_j\delta)\), and \(\widehat c_j(\delta):=c^{b_j}_{b_j\delta}\) for every \(\delta\in\Delta_j\), we have \(\Delta_j\in C_*\). By translation invariance, the same norm estimates as above hold for \(\widehat a_j\), with \(\Sigma\) replaced by \(\Delta_j\) and \(B(b_j,j)\) replaced by \(B(0,j)\). Moreover, \(\|\widehat c_j\|_{\ell^{p'}(\Delta_j)}=1\) and \(\supp\widehat c_j\subseteq\Delta_j\cap\overline{B(0,L)}\). Finally, identity \eqref{eq:sampling-Step3-adjoint-identity} implies
		\[
			R_{\Delta_j,K,p}^*\widehat a_j
			=
			R_{\Delta_j,K,p}^*\widehat c_j.
		\]
		
		By compactness of \(C_*\), passing to a subsequence, we may assume that \(\Delta_j\xrightarrow{w}\Delta\in C_*\). Arguing as in the proof of Lemma~\ref{lem:beta-j-USC}, passing to a further subsequence, we obtain two sequences \(\widehat a\) and \(\widehat c\) on \(\Delta\) with the following property: for every \(\delta\in\Delta\), if \(\delta_j\in\Delta_j\) for all sufficiently large \(j\) and \(\delta_j\to\delta\), then \(\widehat a_j(\delta_j)\longrightarrow\widehat a(\delta)\) and \(\widehat c_j(\delta_j)\longrightarrow\widehat c(\delta)\). By passing to the limit over finite subsets of \(\Delta\), the preceding norm estimates yield \(\widehat a\in\ell^2(\Delta)\cap\ell^{p'}(\Delta)\) with \(\|\widehat a\|_{\ell^{p'}(\Delta)}\leq t\). On the other hand, in view of the common support bound on \(\widehat c_j\), we have \(\supp\widehat c\subseteq\Delta\cap\overline{B(0,L)}\) and \(\|\widehat c\|_{\ell^{p'}(\Delta)}=\lim_{j\to\infty}\|\widehat c_j\|_{\ell^{p'}(\Delta_j)}=1\). In particular, \(\widehat c\in\ell^2(\Delta)\).
		
		Arguing again as in the proof of Lemma~\ref{lem:beta-j-USC}, using Lemma~\ref{lem:PW-Amalgam} and Hölder's inequality with exponents \(p\) and \(p'\) (instead of the Cauchy--Schwarz inequality), we may pass to the limit in the pairings associated with the identities \(R_{\Delta_j,K,p}^*\widehat a_j=R_{\Delta_j,K,p}^*\widehat c_j\), obtaining
		\[
			\sum_{\delta\in\Delta}
			f(\delta)\overline{\widehat a(\delta)}
			=
			\sum_{\delta\in\Delta}
			f(\delta)\overline{\widehat c(\delta)}
		\]
		for every \(f\in\PW{K}{p}\), and hence for every \(f\in\cS(\cN)\cap\PW{K}{2}\). Since \(\widehat a,\widehat c\in\ell^2(\Delta)\), by Lemma~\ref{lem:Schwartz-PWKp} we conclude that \(R_{\Delta,K,2}^*\widehat a=R_{\Delta,K,2}^*\widehat c\). Since \(\Delta\in C_*\), we have \(\ker R_{\Delta,K,2}^*=\{0\}\), and hence \(\widehat a=\widehat c\). But then \(1=\|\widehat c\|_{\ell^{p'}(\Delta)}=\|\widehat a\|_{\ell^{p'}(\Delta)}\leq t<1\), a contradiction.
		
	\end{proof}
	
	\begin{proof}[Proof of Theorem~\ref{thm:critical-sampling}]
		Apply Proposition~\ref{prop:sam-inv-erg-measure} to \(\Gamma\), and fix an invariant ergodic Borel probability measure \(\mu_{\mathrm{low}}\) on \(W(\Gamma)\). This choice depends only on \(\Gamma\) and is independent of \(p\) and of the sampling hypothesis below.
		
		Fix \(1<p<\infty\), and assume that \(\Gamma\) is sampling for \(\PW{K}{p}\) with lower sampling bound \(A>0\). By Proposition~\ref{prop:sampling-weak-limits}, sampling transfers to every configuration in \(W(\Gamma)\), with the same constants. Thus, for every \(\Delta\in W(\Gamma)\), the restriction operator \(R_{\Delta,K,p}:\PW{K}{p}\to\ell^p(\Delta)\) is bounded below, and hence has closed range.
		
		Let \(K'\Subset\operatorname{int}K\) be an arbitrary compact
		convex set, and choose \(\varepsilon>0\) such that
		\(K'_\varepsilon\subseteq K\). Proposition~\ref{prop:sampling-transfer}, with final exponent \(2\), shows that \(\Gamma\) is sampling for \(\PW{K'}{2}\). Stability under weak limits then implies that every \(\Delta\in W(\Gamma)\) is sampling for \(\PW{K'}{2}\). Proposition~\ref{prop:sam-Hilbert-completeness} therefore gives \(\ker R_{\Delta,K,2}^*=\{0\}\) for \(\mu_{\mathrm{low}}\)-almost every \(\Delta\in W(\Gamma)\).
		
		We first show that \(\mu_{\mathrm{low}}\)-almost every \(\Delta \in W(\Gamma)\) is completely interpolating for \(\PW{K}{p}\). Suppose first that \(p\geq2\). Fix a configuration \(\Delta\) satisfying the preceding Hilbert completeness property, and let \(c\in\ell^{p'}(\Delta)\) annihilate \(R_{\Delta,K,p}(\PW{K}{p})\). Since \(\ell^{p'}(\Delta)\subseteq\ell^2(\Delta)\), one has \(c\in\ell^2(\Delta)\). Moreover,
			\[
			\sum_{\delta\in\Delta}
			f(\delta)\overline{c_\delta}=0
			\]
		for every \(f\in\PW{K}{p}\), and hence for every \(f\in\cS(\cN)\cap\PW{K}{2}\). Since the latter is dense in \(\PW{K}{2}\), it follows that \(R_{\Delta,K,2}^*c=0\), and therefore \(c=0\). Thus the annihilator of \(R_{\Delta,K,p}(\PW{K}{p})\) is trivial, so this range is dense in \(\ell^p(\Delta)\). Since it is also closed, it coincides with \(\ell^p(\Delta)\). Hence \(\Delta\) is completely interpolating.

		Assume now that \(1<p<2\), and let \(\cF:=\{\Delta\in W(\Gamma):R_{\Delta,K,p}(\PW{K}{p})\neq\ell^p(\Delta)\}\). Since \(\Delta\in\cF\) if and only if \(\ker R_{\Delta,K,p}^*\neq\{0\}\), fix \(\Delta\in\cF\), choose \(u\in\ker R_{\Delta,K,p}^*\) with \(\|u\|_{\ell^{p'}(\Delta)}=1\), and let \(b\in\Delta\) satisfy \(u_b\neq0\). Setting \(u^{b,L}:=u\mathbf 1_{\Delta\cap B(b,L)}\), with \(L\) a positive integer, we have \(u^{b,L}\to u\) in \(\ell^{p'}(\Delta)\), and hence
		\[
			\|u^{b,L}\|_{\ell^{p'}(\Delta)}\to1,\qquad
			\|R_{\Delta,K,p}^*u^{b,L}\|_{(\PW{K}{p})^*}
			=\|R_{\Delta,K,p}^*(u^{b,L}-u)\|_{(\PW{K}{p})^*}\to0.
		\]
		Thus, for \(L\) sufficiently large, \(c^{b,L}:=u^{b,L}/\|u^{b,L}\|_{\ell^{p'}(\Delta)}\) satisfies \(\|c^{b,L}\|_{\ell^{p'}(\Delta)}=1\), \(\supp c^{b,L}\subseteq\Delta\cap\overline{B(b,L)}\), and \(\|\ell_{\Delta,c^{b,L}}\|_{(\PW{K}{p})^*}<A/4\). By Lemma~\ref{lem:cr-annihilator-density}, choose \(\phi\in\cS(\cN)\) representing \(\ell_{\Delta,c^{b,L}}\) with \(\|\phi\|_{L^{p'}(\cN)}<A/2\), and set \(g:=\Phi_{\Delta,c^{b,L}}-\phi\in\cS(\cN)\cap Z_{p'}\). Since \(Z_{p'}\) is left-translation invariant, \(\cL_{b^{-1}}g\in Z_{p'}\); hence, by density of \((h_r)_{r\geq1}\), we may choose \(r\geq1\) such that
		\[
			\|\Phi_{\Delta,c^{b,L}}-\cL_bh_r\|_{L^{p'}(\cN)}
			\leq\|\phi\|_{L^{p'}(\cN)}+\|\cL_{b^{-1}}g-h_r\|_{L^{p'}(\cN)}<A/2,
		\]
		and hence \(b\in\cB_{L,r}(\Delta)\). We have therefore proved that
		\[
			\cF
			=
			\bigcup_{L,r\geq1}
			\left\{
			\Delta\in W(\Gamma):
			\cB_{L,r}(\Delta)\neq\varnothing
			\right\}.
		\]
		By Lemma~\ref{lem:sampling-single-test}, for every \(L,r\geq1\), the set \(\cB_{L,r}(\Delta)\) is empty for \(\mu_{\mathrm{low}}\)-almost every \(\Delta\in W(\Gamma)\). Since the union above is countable, it follows that \(\mu_{\mathrm{low}}(\cF)=0\).
		
		Let \(\Omega\subseteq W(\Gamma)\) be the resulting conull set. Then \(\Omega\cap\operatorname{supp}\mu_{\mathrm{low}}\) is dense in \(\operatorname{supp}\mu_{\mathrm{low}}\). Fix \(\Delta\in\operatorname{supp}\mu_{\mathrm{low}}\), and choose \(\Delta_j\in\Omega\) such that \(\Delta_j\xrightarrow{w}\Delta\). Since the sampling lower bound \(A\) is uniform on \(W(\Gamma)\), every \(\Delta'\in\Omega\), being also interpolating, satisfies \(\|R_{\Delta',K,p}^{-1}\|\leq A^{-1}\). Thus the configurations \(\Delta_j\) are interpolating with a common interpolation bound. By the observation after Proposition~\ref{prop:interpolation-weak-limits}, we conclude that \(\Delta\) is interpolating with the same bound. Therefore \(\Delta\) is completely interpolating for \(\PW{K}{p}\).
	\end{proof}
	
	\section{Complete Interpolation and Fourier Multipliers}\label{sec:complete-interpolating-nec-cond}
	
	In this section, we prove Theorem~\ref{thm:complete-interpolating-nec-cond}. Apart from some initial technical details arising from the group Fourier transform, the proof follows almost verbatim that of \cite[Theorem~5.1]{MateiMeyerOrtegaCerda2014}. The main difference lies in the final part of the proof, where we need to reduce the problem to the Euclidean setting by means of suitable extension and restriction operators.
	
	Recall that, for \(p\in(1,\infty)\), a function
	\(M\in L^\infty(F')\) is called a Fourier multiplier on
	\(L^p(F)\) if the operator initially defined on \(\cS(F)\) by \(T_Mh:=\cF_F^{-1}(M\cF_Fh)\) extends to a bounded linear operator on \(L^p(F)\).
	
	\begin{proof}[Proof of Theorem~\ref{thm:complete-interpolating-nec-cond}]
		
		Let \(\Gamma\) be a completely interpolating sequence for \(\PW{K}{p}\). We first construct a bounded projection from \(L^p(\cN)\) onto \(\PW{K}{p}\). By Lemma~\ref{lem:uniform-convolution-identity}, there exists \(\eta\in C_c^\infty(\Lambda_+)\) such that \(\tau:=\tau_\eta\) satisfies \(f*\tau=f\) for every \(f\in\PW{K}{p}\). Let \(K'\) be a compact convex subset of \(\Lambda_+\) such that \(\supp\eta\subseteq\operatorname{int}K'\). By the properties of the smooth spectral multipliers, \(h*\tau\in\PW{K'}{p}\) for every \(h\in L^p(\cN)\). Consider the operator
		\[
			S:L^p(\cN)\longrightarrow\ell^p(\Gamma),
			\qquad
			Sh:=\bigl((h*\tau)(\gamma)\bigr)_{\gamma\in\Gamma}.
		\]
		Since \(\Gamma\subseteq\cN\) is uniformly separated, by \cite[Corollary~4.9]{CalziPelosoCarlesonSampling}, its counting measure is a \(p\)-Carleson measure for \(\PW{K'}{p}\).
		Consequently, by the Carleson embedding and Young's inequality,
		\[
			\|Sh\|_{\ell^p(\Gamma)}
			\lesssim
			\|h*\tau\|_{L^p(\cN)}
			\leq
			\|\tau\|_{L^1(\cN)}\|h\|_{L^p(\cN)}.
		\]
		Thus \(S\) is well-defined and bounded. Moreover, since \(\Gamma\) is a completely interpolating sequence, the restriction operator \(R_{\Gamma,K,p}:\PW{K}{p}\to\ell^p(\Gamma)\) is a bounded isomorphism. Consequently,
		\[
			T:=R_{\Gamma,K,p}^{-1}S:L^p(\cN)\longrightarrow\PW{K}{p}
		\]
		is bounded and, by the reproducing property of \(\tau\), satisfies \(Tf=f\) for every \(f\in\PW{K}{p}\). Thus \(T\) is a bounded projection of \(L^p(\cN)\) onto \(\PW{K}{p}\).
		
		We next construct a bounded projection onto \(\PW{K}{p}\) which commutes with left translations. For every \(u\in\cN\), set \(T^{(u)}:=\cL_{u^{-1}}T\cL_u\). By the translation invariance of \(\PW{K}{p}\), each \(T^{(u)}\) is a projection onto \(\PW{K}{p}\) with \(\|T^{(u)}\|=\|T\|\). For \(R>0\), define
		\[
			T_R:=\frac{1}{|B(0,R)|}\int_{B(0,R)}T^{(u)}\,du,
		\]
		where the integral is understood in the strong operator sense. Since all the operators \(T^{(u)}\) have range \(\PW{K}{p}\) and act as the identity on this space, the same holds for \(T_R\). In particular, \(T_R\) is a projection and \(\|T_R\|\leq\|T\|\). By reflexivity and separability of \(L^p(\cN)\), there exists a sequence \(R_j\to\infty\) such that \(T_{R_j}\) converges in the weak operator topology to a bounded operator \(\widetilde T\). Since \(\PW{K}{p}\) is a closed subspace of \(L^p(\cN)\), it is also weakly closed. Hence \(\widetilde T\) takes values in \(\PW{K}{p}\) and acts as the identity on this space, so that it is again a bounded projection onto \(\PW{K}{p}\). Fix \(v\in\cN\). Since \(\cL_vT^{(u)}=T^{(uv^{-1})}\cL_v\), a change of variables gives
		\[
			\|\cL_vT_R-T_R\cL_v\|
			\leq
			\|T\|
			\frac{|B(0,R)v^{-1}\mathbin{\triangle}B(0,R)|}
			{|B(0,R)|},
		\]
		and the right-hand side tends to zero as \(R\to\infty\). Passing to the limit along \((R_j)_j\) in the weak operator topology, we obtain \(\cL_v\widetilde T=\widetilde T\cL_v\) for every \(v\in\cN\).
		
		We now move to the Euclidean setting. Set \(\varphi:=\cF_F^{-1}\eta\in\cS(F)\). Following the proof of \cite[Proposition~5.3]{CalziPeloso2022}, consider the operator \(\cE_{\varphi,0}\), defined on \(\cS(F)\) as the restriction to \(\cN\) of the holomorphic extension \(\cE_\varphi\) constructed therein. More explicitly,
		\[
			(\cE_{\varphi,0}h)(\zeta,x)
			:=
			\cF_F^{-1}\left[
			(\cF_Fh)(\cF_F\varphi)
			e^{-\langle\,\cdot\,,\Phi(\zeta)\rangle}
			\right](x).
		\]
		As shown therein, there exists a constant \(C>0\) such that
		\[
			\|\cE_{\varphi,0}h\|_{L^p(\cN)}
			\leq C\|h\|_{L^p(F)},
			\qquad h\in\cS(F).
		\]
		Hence, by density, \(\cE_{\varphi,0}\) extends uniquely to a bounded linear operator from \(L^p(F)\) into \(L^p(\cN)\), which we denote by the same symbol.
		
		Consider also the restriction operator \(\cR:\PW{K}{p}\ni f\mapsto f(0,\cdot)\in\PW{K}{p}(F)\). To see that \(\cR\) is bounded, observe that the identity \(f=f*\tau\) gives
		\[
			f(0,x)=
			\int_E\int_F
			f(\zeta,y)\tau(-\zeta,x-y)\,dy\,d\zeta,
		\]
		and thus, by Minkowski's, Young's and H\"older's inequalities,
		\[
			\|f(0,\cdot)\|_{L^p(F)}
			\leq
			\int_E
			\|f(\zeta,\cdot)\|_{L^p(F)}
			\|\tau(-\zeta,\cdot)\|_{L^1(F)}\,d\zeta
			\leq
			\|f\|_{L^p(\cN)}
			\left(
			\int_E\|\tau(-\zeta,\cdot)\|_{L^1(F)}^{p'}\,d\zeta
			\right)^{1/p'}.
		\]
		
		We can therefore define the bounded operator
		\[
			Q:=\cR\widetilde T\cE_{\varphi,0}:
			L^p(F)\longrightarrow\PW{K}{p}(F).
		\]
		Since \(\widetilde T\) commutes with left translations
		and both \(\cE_{\varphi,0}\) and \(\cR\) intertwine
		translations on \(F\) with central translations on
		\(\cN\), one can easily see that the operator \(Q\) commutes with every translation on \(F\). Moreover, if \(h\in\cS(F)\cap\PW{K}{p}(F)\), then \(\cE_{\varphi,0}h\in\PW{K}{p}\) and \(Qh=\cR\widetilde T\cE_{\varphi,0}h=\cR\cE_{\varphi,0}h=h\). By Lemma~\ref{lem:Schwartz-PWKp}, applied in the Euclidean setting, the same holds for every \(h\in\PW{K}{p}(F)\). Thus \(Q\) is a bounded translation-invariant projection of \(L^p(F)\) onto \(\PW{K}{p}(F)\).
		
		Since \(Q\) is bounded and translation invariant, it is a Fourier multiplier operator with symbol \(M\in L^\infty(F')\). As \(Q\) acts as the identity on \(\PW{K}{p}(F)\), taking \(h=\cF_F^{-1}\eta'\) for arbitrary \(\eta'\in C_c^\infty(\operatorname{int}K)\) gives \(M\eta'=\eta'\). Hence \(M=1\) almost everywhere on \(\operatorname{int}K\). On the other hand, since the range of \(Q\) is contained in \(\PW{K}{p}(F)\), taking \(\eta'\in C_c^\infty(F'\setminus K)\) gives \(M\eta'=0\). Thus \(M=0\) almost everywhere on \(F'\setminus K\). Finally, since \(K\) is convex, its boundary has measure zero, and therefore \(M=\chi_K\) almost everywhere on \(F'\).
	\end{proof}
	
	\section*{AI DISCLOSURE STATEMENT}
	
	I used OpenAI's ChatGPT to assist me with some of the computations
	that initially led to the partial results outlined at the beginning
	of Sections~\ref{sec:critical-interpolation}
	and~\ref{sec:critical-sampling}. Subsequently, with further
	assistance from ChatGPT and additional input from Joaquim Ortega-Cerdà,
	a highly technical probabilistic proof of the full results was
	developed using point processes and their intensities, without
	relying on ergodicity. I then simplified this approach by
	introducing ergodicity, thereby obtaining the proofs of the
	two technical lemmas presented in the first version of this
	preprint. Finally, ChatGPT suggested a further simplification
	of these proofs, which improves the clarity and readability
	of the present paper and eliminates the need for Appendix~A
	of the first version. This simplification was my main motivation
	for preparing a second version of this preprint. ChatGPT also
	assisted me in checking several computations and in drafting
	and revising the exposition. I have independently read and
	verified the entire manuscript and assume full responsibility
	for all mathematical claims, arguments, and their presentation.

\end{document}